\documentclass[12pt]{amsart}
\usepackage[T1]{fontenc}
\usepackage[pdftex]{color,graphicx}
\usepackage{bbm} 
\usepackage{amsmath}
\usepackage{mathabx}
\usepackage[normalem]{ulem}
\usepackage{dsfont}
\usepackage{url}
\usepackage{mathtools}
\mathtoolsset{showonlyrefs=false}
\usepackage{anysize}
\usepackage{nicefrac}
\usepackage{geometry}
\marginsize{2.0cm}{2.0cm}{2.0cm}{2.0cm}
\usepackage{amssymb}
\usepackage{hyperref}
\usepackage{color}
\usepackage{orcidlink}
\usepackage[dvipsnames]{xcolor}

\usepackage{soul}
\theoremstyle{plain}
\numberwithin{equation}{section}
\newtheorem{theorem}{Theorem}[section]
\newtheorem{lemma}[theorem]{Lemma}

\newtheorem{definition}[theorem]{Definition}

\newcommand{\GG}{\mathsf{G}}
\newcommand{\FF}{\mathsf{F}}
\newcommand{\RR}{\mathsf{R}}
\newcommand{\cC}{\mathcal{C}}

\newcommand{\ii}{\mathsf{i}}

\newcommand{\CC}[1]{\left[ #1 \right]}
\newcommand{\PP}[1]{\left( #1 \right)}
\newcommand{\LL}[1]{\left\{ #1 \right\}}
\newcommand{\abs}[1]{\left|#1\right|}
\newcommand{\norm}[1]{\left|\left|#1\right|\right|}

\newcommand{\ud}{\mathrm{d}}

\newcommand{\Ex}{\mathbb{E}}
\renewcommand{\Pr}{\mathbb{P}}
\newcommand{\R}{\mathbb{R}}

\newcommand{\Z}{\mathbb{Z}}
\newcommand{\indicator}[1]{\mathds{1}_{\LL{#1}}}

\newcommand{\supp}{\operatorname{supp}}

\newcounter{hyp}

\title[Demmel condition number for random circulant matrices]{Singularity and limiting law of the Demmel condition number for random circulant matrices}

\author{Paulo~Manrique\orcidlink{00000-0002-4908-5514}}
\address{
\url{https://orcid.org/0000-0002-4908-5514}}
\email{alef28bet@gmail.com}



\begin{document}

\begin{abstract} Inspired by the notion of the Demmel condition number, we define the $q$--Demmel condition number of a nonsingular matrix $A$ as \[ \kappa_{D,q}(A) := \PP{\sum_{k} \sigma_{k}^{q}(A)}^{1/q} \norm{A^{-1}}_2. \] We investigate the asymptotic behavior of the $q$--Demmel condition number for random circulant matrices $\mathcal{C}_n$. For the classical condition number, defined as the product of the spectral norms of a matrix and its inverse, it is known that, under an appropriate normalization, its limiting distribution is of Fréchet type. The normalization accounts for the asymptotic behavior of the largest singular value, which coincides with the spectral norm of the matrix, thereby revealing that the asymptotic behavior of the condition number is governed by the smallest singular value. In the present work, we establish that the same phenomenon occurs for the $q$--Demmel condition number. Furthermore, motivated by the fact that the logarithm of the condition number provides an approximate measure of the loss of numerical precision when solving a linear system, we seek to understand the asymptotic behavior of \[ \Ex\PP{\ln \kappa_{D,q}(\mathcal{C}_n)}. \] This problem is particularly relevant, as it naturally leads to the question of determining the rate of convergence of the smallest singular value of a random circulant matrix to its limiting distribution. Establishing such a rate constitutes the main contribution of this work. It is known that the smallest singular value of a random circulant matrix converges in distribution to a Rayleigh random variable, without any further normalization, provided that the underlying random variables possess a finite absolute moment of order $2+\delta$ for some $\delta>0$. To establish the rate of convergence, we impose the stronger moment condition that the underlying random variables have a finite third absolute moment. \end{abstract}

\maketitle

\section{Introduction}

The study of random matrices is currently a very active area of research. Among the most extensively studied models are square random matrices whose entries are independent and identically distributed (i.i.d.) random variables, and symmetric random matrices whose entries on and above the main diagonal are i.i.d. random variables \cite{Tropp_2026}. Central problems in random matrix theory include understanding the collective behavior of eigenvalues and singular values, as well as the behavior of their extreme values. In the context of singular values, the analysis of the largest singular value, $\sigma_{\max}$, has proved to be relatively tractable. In contrast, the study of the smallest singular value, $\sigma_{\min}$, presents substantially greater challenges. Even in the classical setting of Bernoulli or standard Gaussian entries, the analysis of $\sigma_{\min}$ is a highly nontrivial problem. For both the i.i.d. and symmetric random matrix models, non-asymptotic estimates for the smallest singular value have been established. It is straightforward to show that a square random matrix with i.i.d. entries drawn from a continuous distribution, as well as a symmetric random matrix whose entries on and above the main diagonal are drawn independently from such a distribution, is almost surely nonsingular. Equivalently, $\sigma_{\min}\neq 0$ almost surely, regardless of the dimension of the matrix. The situation becomes considerably more delicate when the underlying random variables follow a discrete distribution. Under a suitable anti-concentration condition, together with the assumption that the underlying random variables are sub-Gaussian, it can be shown that the probability of the singularity event $\LL{\sigma_{\min}=0}$ decays exponentially to zero as the dimension of the matrix tends to infinity \cite{Campos_2025,Jain_2021,Rudelson_2008}.

For both the i.i.d. and symmetric random matrix models, the limiting distribution of the smallest singular value, $\sigma_{\min}$, has been established \cite{Edelman_1988,Erdos_Schlein_Yau_2011,Tao_Vu_2010,Tao_Vu_2011}. This is particularly relevant from a numerical analysis perspective, since the magnitude of $\sigma_{\min}$ provides insight into the sensitivity of a matrix to perturbations that may compromise the accuracy and reliability of computations performed in finite-precision arithmetic, such as solving linear systems or performing matrix-vector and matrix-matrix multiplications \cite{golub2013matrix,Higham_2002}.

Indeed, the smallest singular value, $\sigma_{\min}$, measures the distance of a matrix to the set of singular matrices with respect to the spectral norm. More precisely, let $A$ be a nonsingular square matrix and let $\mathcal{S}$ denote the set of singular matrices of the same dimension. Then, with respect to any induced matrix norm, \[ \operatorname{dist}(A,\mathcal{S}) = \min_{\det(B)=0} \norm{A-B} = \frac{1}{\norm{A^{-1}}}. \] Although this distance depends on the choice of matrix norm, for both the spectral norm and the Frobenius norm, one has \[ \operatorname{dist}(A,\mathcal{S}) = \sigma_{\min}(A). \] Consequently, a small value of $\sigma_{\min}(A)$ indicates that $A$ is close to being singular and that its numerical inversion may be highly sensitive to perturbations and rounding errors arising from finite-precision arithmetic.

It is worth noting that, more generally, the singular values of a matrix $A$, not necessarily square or with real entries, are defined as the eigenvalues of the positive semidefinite square root $\sqrt{A^*A}$, where $A^*$ represents the conjugate transpose of the matrix $A$.

In the context of numerical analysis, the behavior of both the smallest and the largest singular values, $\sigma_{\min}$ and $\sigma_{\max}$, is of interest, as they jointly determine the so-called {\it condition number} $\kappa(A)$ of a matrix $A$ with respect to the spectral norm. More generally, the condition number of a square matrix $A$ is defined as \[ \kappa(A) := \norm{A}\norm{A^{-1}}, \] if $A$ is nonsingular, and $\kappa(A)=\infty$ otherwise.

Other structured random matrix models for which the behavior of singular values has been investigated include Toeplitz and circulant matrices, the latter being a particular class of Toeplitz matrices. These models are characterized by having constant entries along each diagonal. This structural property introduces intrinsic stochastic dependencies among rows and columns, preventing the techniques developed for the i.i.d. and symmetric random matrix models from being directly applied to these settings. In the case of circulant matrices, this diagonal structure, together with the additional property that successive rows are obtained by cyclically shifting the entries of the first row, makes it possible to derive explicit expressions for both their eigenvalues and singular values.

A circulant matrix $\mathcal{C}_n$ of order $n$ is a matrix of the form \[ \mathcal{C}_n := \CC{ \begin{array}{ccccc} \xi_0 & \xi_1 & \ldots & \xi_{n-2} & \xi_{n-1} \\ \xi_{n-1} & \xi_0 & \ldots & \xi_{n-3} & \xi_{n-2} \\ \vdots & \vdots & \ddots & \vdots & \vdots \\ \xi_1 & \xi_2 & \ldots & \xi_{n-1} & \xi_0 \end{array}}. \] This particular structure allows the eigenvalues of $\mathcal{C}_n$ to be expressed explicitly as \[ Z_k(\xi) = \sum_{j=0}^{n-1} \xi_j \exp\PP{\ii 2\pi \frac{jk}{n}}, \quad k=0,\ldots,n-1. \] Since $\mathcal{C}_n$ is a normal matrix, its singular values are precisely the absolute values of its eigenvalues, namely, $\abs{Z_k(\xi)}$, for $k=0,\ldots,n-1$. Consequently, the extreme singular values of $\mathcal{C}_n$ are given by \[ \sigma_{\min}(\mathcal{C}_n) = \min_{k} \abs{Z_k(\xi)}, \quad \sigma_{\max}(\mathcal{C}_n) = \max_{k} \abs{Z_k(\xi)}. \] When the underlying random variables $\xi_0,\ldots,\xi_{n-1}$ are assumed to be i.i.d., a random circulant matrix is entirely determined by only $n$ independent random variables. This is in sharp contrast to the full i.i.d. and symmetric random matrix models, both of which involve $\operatorname{O}(n^2)$ independent random variables, where $n$ denotes the order of the matrix.

In \cite{barrera2022asymptotic}, the joint asymptotic behavior of the smallest and largest singular values, $\sigma_{\min}(\mathcal{C}_n)$ and $\sigma_{\max}(\mathcal{C}_n)$, of random circulant matrices is investigated. Under the assumption that the underlying random variables are non-degenerate and i.i.d., with zero mean and unit variance, and satisfy the moment condition $\Ex{\abs{\xi_0}^{2+\delta}} < \infty$ for some $\delta>0$, it is shown that \begin{equation} \label{eqn:singulares.circulante} \lim_{n\to\infty} \Pr\PP{ \sigma_{\min}(\mathcal{C}_n)\leq x, \frac{\sigma_{\max}(\mathcal{C}_n)-a_n}{b_n}\leq y } = \RR(x)\GG(y), \qquad \mbox{for $x\geq 0$ and $y\in\R$}, \end{equation} where \begin{equation} \label{eqn:distribucion.limite} \RR(x) = 1-\exp(-x^2/2),\; x\geq 0, \qquad \GG(y)=\exp(-e^{-y}),\; y\in\R, \end{equation} are the cumulative distribution functions of the Rayleigh and Gumbel distributions, respectively, and the normalizing constants are given by \[ a_n = \sqrt{n\log(n/2)},\qquad b_n = \frac{1}{2}\sqrt{\frac{n}{\log(n/2)}}, \quad n\geq 3. \]
In particular, this result establishes the asymptotic independence of the smallest singular value and the appropriately normalized largest singular value. It is also worth emphasizing that, unlike the largest singular value, the smallest singular value converges in distribution without requiring any normalization.

As a consequence of this result, under the aforementioned assumptions and an appropriate normalization, the condition number $\kappa(\mathcal{C}_n)$ converges in distribution to a Fréchet distribution. More precisely, \[ \lim_{n\to\infty} \Pr\PP{ \frac{\kappa(\mathcal{C}_n)} {\sqrt{\frac{1}{2}n\log n}} \leq z} = \exp(-z^{-2})\mathds{1}_{\LL{z>0}}. \] 

The notion of condition number introduced above can be generalized by considering different matrix norms. In general, understanding the behavior of both extreme singular values can be a challenging task. In an effort to reduce the computational complexity associated with the evaluation of the classical condition number (related with spectral norm), the so-called {\it Demmel condition number} was introduced \cite{Demmel_1988,Edelman_1988,Dharmawansa_2013}. For a nonsingular matrix $A$, it is defined as \[ \kappa_D(A) := \norm{A}_F \norm{A^{-1}}_2, \] where $\norm{A}_F$ denotes the Frobenius norm of $A$, given by \[ \norm{A}_F := \sqrt{\sum_{i,j=1}^{n} \abs{A_{ij}}^2} = \sqrt{\sum_{i=1}^{n} \sigma_i^2(A)}, \] which is computationally easier to evaluate than the spectral norm. Furthermore, observe that \[ \kappa_D(A) = \frac{\norm{A}_F}{\norm{A}_2}\kappa_2(A). \] Since \[ \norm{A}_2 \leq \norm{A}_F \leq \sqrt{n}\norm{A}_2, \] it follows that \[ \kappa_2(A) \leq \kappa_D(A) \leq \sqrt{n}\kappa_2(A). \] Note that $\kappa_2(I_n)=1$, whereas $\kappa_D(I_n)=\sqrt{n}$. From a geometric perspective, recall that \[ \operatorname{dist}_F(A,\mathcal{S}) = \sigma_{\min}(A). \] Consequently, \[ \frac{1}{\kappa_D(A)} = \frac{\operatorname{dist}_F(A,\mathcal{S})}{\norm{A}_F}, \] which provides a geometric interpretation of the reciprocal of the Demmel condition number as the relative distance to singularity with respect to the Frobenius norm. In the circulant setting, observe that \[ \norm{\mathcal{C}_n}_F^2 = n\sum_{j=0}^{n-1}\abs{\xi_j}^2, \] and hence \[ \frac{\kappa_D(\mathcal{C}_n)}{n} = \frac{ \sqrt{\frac{1}{n}\sum_{j=0}^{n-1}\abs{\xi_j}^2} }{ \sigma_{\min}(\mathcal{C}_n) }. \] Assume that the underlying random variables $\LL{\xi_k}_{k\geq 0}$ defining $\mathcal{C}_n$ are i.i.d., with zero mean and unit variance, and that there exists $\delta>0$ such that $\Ex{\abs{\xi_0}^{2+\delta}}<\infty$. By the strong law of large numbers, \[ \sqrt{\frac{1}{n}\sum_{j=0}^{n-1}\abs{\xi_j}^2} \stackrel{\mathrm{a.s.}}{\longrightarrow} 1. \] Moreover, since $\sigma_{\min}(\mathcal{C}_n)$ converges in distribution to a Rayleigh random variable $\RR$ satisfying $\Pr\PP{\RR>0}=1$, it follows from Slutsky's theorem and the continuous mapping theorem that \[ \frac{\kappa_D(\mathcal{C}_n)}{n/\sqrt{2}} \stackrel{d}{\longrightarrow} \frac{\sqrt{2}}{\RR}. \] Thus, under the normalization above, the Demmel condition number of a random circulant matrix converges in distribution to the reciprocal of a Rayleigh random variable, which follows a Fréchet distribution. This observation motivates the following question, posed by Gerardo Barrera. For a given $q>0$, define the {\it $q$--Demmel condition number} of a nonsingular matrix $A$ by \[ \kappa_{D,q}(A) := \PP{\sum_{k}\sigma_k^q(A)}^{1/q}\norm{A^{-1}}_2. \] 
Thus a natural question is: Does there exist a sequence of positive normalizing constants $d_n$ such that $d_n\kappa_{D,q}(\mathcal{C}_n)$ converges in distribution to a non-degenerate Fréchet distribution?

In the present work, we provide an affirmative answer to this question. Furthermore, since the condition number quantifies the sensitivity of a matrix to perturbations, it is worth recalling that $\log_{10}(\kappa(A))$ provides an approximate measure of the number of decimal digits of accuracy that may be lost when solving a linear system $Ax=b$. Motivated by this observation, in the circulant setting, we investigate the asymptotic behavior of \[ \Ex\PP{\ln\kappa_{D,q}(\mathcal{C}_n)}. \] As will become apparent in the sequel, this question naturally leads to the study of the discrepancy \[ \abs{\sigma_{\min}(\mathcal{C}_n(\xi)) - \sigma_{\min}(\mathcal{C}_n(Z))}, \] where $\mathcal{C}_n(\xi)$ denotes the random circulant matrix generated by a sequence $\LL{\xi_k}_{k\geq 0}$ of i.i.d. random variables with zero mean, unit variance, and finite third absolute moment, whereas $\mathcal{C}_n(Z)$ denotes the random circulant matrix generated by a sequence of i.i.d. standard Gaussian random variables. The study of this discrepancy is of independent interest, as it provides a means of establishing a quantitative rate of convergence of the smallest singular value to its limiting distribution, whose existence follows from the aforementioned results.

The remainder of the paper is organized as follows. In Section \ref{sec:main.theorems}, we state our main results and discuss their implications. Section \ref{sec:proofs} is devoted to the proofs of the main results.\\

I would like to express my sincere gratitude to Hilda Z. V., Marceline X., Sophie X., Kusy X., and Yanay X., whose support made the completion of this work possible.\\

The main ideas, results, and proof strategy of this paper were developed by the author. During the preparation of the manuscript, ChatGPT, GPT--6.1 Sol model, was used as auxiliary tools to check and refine certain technical details and to assist with language editing. All AI-assisted material included in the manuscript was independently reviewed and verified by the author, who takes full responsibility for the mathematical content and final text.

\section{Main Results}
\label{sec:main.theorems}

Throughout this work, we adopt the following notation. The symbol $\mathbb{N}_0$ denotes the set of nonnegative integers. The notation $\abs{\cdot}$ denotes the Euclidean norm of a vector, including the modulus of a complex number under the natural identification of $\mathbb{C}$ with $\R^2$. The symbols $C,c,c_0,c_1,\ldots$ denote positive constants whose values may vary from line to line.\\

The first result, stated below, establishes conditions under which there exists a normalization of $\kappa_{D,q}$ such that the resulting sequence converges in distribution to a non-degenerate limiting law.

\begin{theorem}[Universal limiting law for the $q$-th Demmel condition number for $\cC_n$]
\label{thm:circulant.demmel.q}
Let $(\xi_j)_{j\in \mathbb{N}_0}$ be a sequence of independent and identically distributed random variables with zero-mean and unit variance. In addition, we assume the finiteness of the absolute $2(q+\delta_q)$-th-moment for small $\delta_q>0$ and $q\geq 3/2$. Then the $q$-th  random  Demmel condition number $\kappa_{D,q}$ satisfies
\begin{equation}
\frac{\sqrt{2}(\Gamma\left(\frac{q}{2}+1\right))^{-1/q}}{n^{1/q+1/2}} \kappa_{D,q} \stackrel{\mathrm{dist}}{\longrightarrow} \FF,\quad \textrm{ as } \quad n\to \infty,
\end{equation}
where the random variable $\FF$ has Fr\'echet distribution, i.e., $\FF(x) = \exp(-z^{-2})\mathds{1}_{\LL{z>0}}$, and $\Gamma$ is the usual Gamma function.
\end{theorem}

As before, the normalization compensates for the contribution of the {\it energy of the circulant matrix}, represented by the sum of the powers of its singular values, so that the asymptotic behavior of the $q$--Demmel condition number is entirely determined by the smallest singular value. \\

The following result describes the asymptotic behavior of 
the logarithm of the $q$--Demmel condition number. This result 
is particularly relevant, as it motivates the study of the 
rate of convergence of $\sigma_{\min}\PP{\mathcal{C}_n}$ 
to its limiting distribution 
(see Theorem \ref{thm:velocidad.convergencia}).

Another noteworthy aspect of this result is the role of 
the integrability assumption on the modulus of the 
characteristic function which is assumed in order to controll the behavior of 
$\sigma_{\min}\PP{\mathcal{C}_n}$ near zero. To illustrate 
this issue, suppose that the underlying random variables 
$\xi_j$ follow a Rademacher distribution, i.e.,
\[
\Pr\PP{\xi_0=-1}=\Pr\PP{\xi_0=+1}=\frac{1}{2}.
\]
Then, for even $n$, the probability of the event
\[
Z_0(\xi)=\sum_{j=0}^{n-1}\xi_j=0
\]
is at least $\frac{1}{\sqrt{2n}}$. Consequently, the 
probability that $\mathcal{C}_n$ is singular is strictly 
positive. In particular, for every $q\geq 2$ and even $n$,
\[
\Ex{\kappa_{D,q}\PP{\mathcal{C}_n}}=+\infty,
\qquad
\Ex{\ln\kappa_{D,q}\PP{\mathcal{C}_n}}=+\infty.
\]
This divergence occurs despite the fact that the logarithm 
of the numerator of the $q$--Demmel condition number 
exhibits a well-controlled asymptotic behavior. Indeed, 
by Lemma \ref{lem:q.norma.rademacher},
\[
\frac{1}{q}\PP{1+\frac{q}{2}}\ln n
\leq
\frac{1}{q}\Ex\,{\ln\PP{
\sum_{k=0}^{n-1}\sigma_k^q\PP{\mathcal{C}_n}}}
\leq
\frac{1}{q}\PP{1+\frac{q}{2}}\ln n+C_q,
\]
where $C_q>0$ is a constant depending only on $q\geq 2$.

\begin{theorem}
\label{eqn:expectation.ln.kappa.q}
Let $(\xi_j)_{j\in\mathbb{N}_0}$ be a sequence of independent 
and identically distributed random variables with zero mean 
and unit variance. Assume that the characteristic function 
$\phi_0$ of $\xi_0$ satisfies $|\phi_0|\in L^1(\R)$. 
Fix $q\geq 2$ and suppose that there exists $\delta_q>0$ 
such that
\[
\Ex{\abs{\xi_0}^{2(q+\delta_q)}}<+\infty.
\]
Then, as $n\to\infty$,
\begin{equation}
\Ex\PP{\ln\kappa_{D,q}(\mathcal{C}_n)}
-\frac{2+q}{2q}\ln n
\longrightarrow
\frac{1}{q}\ln\Gamma\left(\frac{q}{2}+1\right)
+\frac{\gamma-\ln(2)}{2},
\end{equation}
where $\Gamma$ denotes the Gamma function and $\gamma$ 
is the Euler--Mascheroni constant.
\end{theorem}

The proof of Theorem \ref{eqn:expectation.ln.kappa.q} naturally leads to the problem of establishing a quantitative rate of convergence of $\sigma_{\min}(\mathcal{C}_n)$ to its limiting distribution. As mentioned above, this limiting distribution is known to be Rayleigh whenever the underlying random variables possess a finite absolute moment of order $2+\delta$ for some $\delta>0$. Establishing such a rate provides a deeper understanding of the behavior of random circulant matrices near singularity. In order to derive a meaningful quantitative bound, we impose the stronger moment assumption that the underlying random variables have a finite third absolute moment.\\

To state the main result of this work, we introduce the 
following notation. Let $(\xi_j)_{j\in\mathbb{N}_0}$ be 
a sequence of random variables, and define
\[
Z_k(\xi) = \sum_{j=0}^{n-1} \xi_j 
\exp\PP{\ii 2\pi \frac{jk}{n}},\quad
M_{n,\xi} := \min_{0\leq k<n}\abs{Z_k(\xi)}.
\]
Let $(g_j)_{j\in\mathbb{N}_0}$ be a sequence of independent 
standard Gaussian random variables, and define $Z_k(g)$ 
and $M_{n,g}$ analogously. We then define
\begin{equation}
\label{diferencia.guassiana}
\Delta_n := \sup_{t\geq 0} \abs{
\Pr\PP{M_{n,\xi}\leq t}
-\Pr\PP{M_{n,g}\leq t}
}.
\end{equation}

\begin{theorem}
\label{thm:velocidad.convergencia}
Let $(\xi_j)_{j\in\mathbb{N}_0}$ be a sequence of independent 
and identically distributed real-valued random variables 
satisfying
\begin{equation}
\label{third.moment}
\Ex{\xi_0}=0,\quad 
\Ex{\xi_0^2}=1,\quad 
\beta_3:=\Ex{\abs{\xi_0}^3}<\infty.
\end{equation}
Then, for every fixed $A>0$, there exists a finite constant 
$C_{\xi,A}>0$ such that, for all $n\geq 3$,
\begin{equation}
\label{velocity.main}
\Delta_n \leq C_{\xi,A}(\log n)^{-A}.
\end{equation}
\end{theorem}

The final result of this work addresses the dependence structure of the eigenvalues of random circulant matrices, revealing their asymptotic independence as the dimension of the matrix tends to infinity.

\begin{theorem}[Rate of approximation for the product of moduli]
\label{thm:rate.cross.moment}
Let $\xi_0,\xi_1,\ldots$ be independent and identically 
distributed real-valued random variables satisfying
\[
\Ex{\xi_0}=0,\quad 
\Ex{\xi_0^2}=1,\quad 
\beta_3:=\Ex{\abs{\xi_0}^3}<\infty.
\]
Let 
$Z_k(\xi)=\sum_{j=0}^{n-1}\xi_j\exp(2\pi i k j/n)$, 
and let $Z\sim N_4(0,\frac{1}{2}I_4)$ be a Gaussian random 
vector, where $I_4$ denotes the $4\times 4$ identity matrix. 
Define
\[
g(x)=\sqrt{x_1^2+x_2^2}\sqrt{x_3^2+x_4^2},
\quad x\in\R^4.
\]
Then there exists an absolute constant $C>0$ such that, 
for all integers $0<k<k'<n/2$,
\begin{equation}
\label{eqn:rate.cross.moment}
\sup_{t\in\R}\abs{
\Pr\PP{\frac{1}{n}\abs{Z_k(\xi)Z_{k'}(\xi)}>t}
-\Pr\PP{g(Z)>t}
}
\leq C\beta_3 n^{-1/4}.
\end{equation}
\end{theorem}

\section{Proofs}
\label{sec:proofs}

\subsection{Proof of Theorem~\ref{thm:circulant.demmel.q}}

Let $g_q:=\Gamma\PP{\frac{q}{2}+1}$ and define
$
Y_n:=\frac{1}{n}\sum_{k=0}^{n-1}
\abs{\frac{Z_k(\xi)}{\sqrt{n}}}^q.
$
For any $\varepsilon>0$, an application of Markov's inequality 
yields
\begin{align*}
\Pr\PP{\abs{Y_n-g_q}>\varepsilon}
&=\Pr\PP{\abs{Y_n-g_q}^2>\varepsilon^2}\\
&\leq \frac{1}{\varepsilon^2}\Ex{\abs{Y_n-g_q}^2}\\
&=\frac{1}{\varepsilon^2}
\PP{\Ex{Y_n^2}-2g_q\Ex{Y_n}+g_q^2}.
\end{align*}
By Lemma~\ref{lem:gaussian.approx.first.moment}, we have
\[
g_q\Ex{Y_n}\longrightarrow g_q^2
\qquad\text{as }n\to\infty.
\]

Since the underlying random variables are real-valued, observe 
that $\abs{Z_k(\xi)}=\abs{Z_{n-k}(\xi)}$ for $1\leq k<n$. 
Consequently, setting $m_n:=\lfloor(n-1)/2\rfloor$, we have
\[
Y_n=\frac{2}{n}\sum_{k=1}^{m_n}
\abs{\frac{Z_k(\xi)}{\sqrt{n}}}^q+R_n,
\]
where
\[
R_n:=\frac{1}{n}\abs{\frac{Z_0(\xi)}{\sqrt{n}}}^q
+\frac{\mathds{1}_{\LL{n\text{ is even}}}}{n}
\abs{\frac{Z_{n/2}(\xi)}{\sqrt{n}}}^q.
\]

By the uniform moment bounds in 
Lemma~\ref{lem:gaussian.approx.first.moment}, the contribution 
of $R_n$ to the second moment of $Y_n$ is of order 
$\operatorname{O}(n^{-1})$. Thus,
\begin{align*}
\Ex\CC{Y_n^2}
&=\frac{4}{n^2}\sum_{k=1}^{m_n}
\Ex{\abs{\frac{Z_k(\xi)}{\sqrt{n}}}^{2q}}\\
&\quad+\frac{8}{n^2}\sum_{1\leq k<k'\leq m_n}
\Ex\PP{
\abs{\frac{Z_k(\xi)}{\sqrt{n}}}^q
\abs{\frac{Z_{k'}(\xi)}{\sqrt{n}}}^q
}
+\operatorname{O}(n^{-1}).
\end{align*}

The first term on the right-hand side tends to zero as 
$n\to\infty$, by Lemma~\ref{lem:gaussian.approx.first.moment}. 
As for the second term, the number of summands is
\[
\binom{m_n}{2}
=\frac{n^2}{8}-\operatorname{O}(n).
\]
Therefore, by Lemma~\ref{lem:gaussian.approx.cross.moment},
\[
\Ex{Y_n^2}\longrightarrow g_q^2
\qquad\text{as }n\to\infty.
\]

Combining these observations, we conclude that
\[
Y_n\stackrel{\mathrm{Pr}}{\longrightarrow}g_q,
\]
or, equivalently,
\[
\frac{\PP{\Gamma\PP{\frac{q}{2}+1}}^{-1/q}}
{n^{1/q+1/2}}
\left(\sum_{k=0}^{n-1}\abs{Z_k(\xi)}^q\right)^{1/q}
\stackrel{\mathrm{Pr}}{\longrightarrow}1.
\]
Finally, combining this convergence with the limiting 
distribution of the smallest singular value given in 
\eqref{eqn:distribucion.limite}, and applying Slutsky's theorem 
and the continuous mapping theorem, we obtain
\[
\frac{\sqrt{2}\PP{\Gamma\PP{\frac{q}{2}+1}}^{-1/q}}
{n^{1/q+1/2}}
\kappa_{D,q}(\mathcal{C}_n)
\stackrel{\mathrm{dist}}{\longrightarrow}\FF,
\qquad\text{as }n\to\infty.
\]

\begin{lemma}[Gaussian approximation: first moment]
\label{lem:gaussian.approx.first.moment}
Under the assumptions of Theorem \ref{thm:circulant.demmel.q}, 
let
\[
Z_k(\xi)=\sum_{j=0}^{n-1}\xi_j
\exp\PP{\ii 2\pi jk/n}.
\]
Let $Z$ be a centered Gaussian random vector in $\R^2$ with 
covariance matrix $\frac{1}{2}I_2$, where $I_2$ denotes the 
$2\times 2$ identity matrix. Then, for every 
$k\in\{0,\ldots,n-1\}$ such that $k\neq 0$ and $k\neq n/2$ 
when $n$ is even, we have
\[
\abs{
\Ex\PP{\abs{\frac{Z_k(\xi)}{\sqrt{n}}}^q-\abs{Z}^q}
}
=\operatorname{O}\PP{
n^{-\frac{\delta_q}{2(q+\delta_q)}}
},
\]
where the implicit constant depends only on $q$ and the 
distribution of $\xi_0$.
\end{lemma}

\begin{proof}
Using the tail integral representation of the expectation, 
we obtain
\begin{align*}
&\abs{\Ex\PP{
\abs{\frac{Z_k(\xi)}{\sqrt{n}}}^{q}-\abs{Z}^{q}}} =
\abs{\int_{0}^{\infty} qt^{q-1}
\CC{
\Pr\PP{\abs{\frac{Z_k(\xi)}{\sqrt{n}}}>t}
-\Pr\PP{\abs{Z}>t}
}\ud t}\\
&\quad \leq
\int_{0}^{T} qt^{q-1}
\abs{
\Pr\PP{\abs{\frac{Z_k(\xi)}{\sqrt{n}}}>t}
-\Pr\PP{\abs{Z}>t}
}\ud t\\
&\qquad +
\int_{T}^{\infty} qt^{q-1}
\CC{
\Pr\PP{\abs{\frac{Z_k(\xi)}{\sqrt{n}}}>t}
+\Pr\PP{\abs{Z}>t}
}\ud t,
\end{align*}
where the truncation parameter $T>0$ will be specified later.

By the multivariate Berry--Esseen theorem for convex sets
\cite{Bentkus_2005}, uniformly over all admissible frequencies $k$,
\[
\sup_{t\geq 0}
\abs{
\Pr\PP{\abs{\frac{Z_k(\xi)}{\sqrt{n}}}>t}
-\Pr\PP{\abs{Z}>t}
}
\leq \frac{C}{\sqrt{n}},
\]
where $C>0$ is independent of $n$ and $k$. Consequently,
\begin{equation}
\label{eqn:berry.essen.T}
\begin{aligned}
&\int_{0}^{T} qt^{q-1}
\abs{
\Pr\PP{\abs{\frac{Z_k(\xi)}{\sqrt{n}}}>t}
-\Pr\PP{\abs{Z}>t}
}\ud t\\
&\qquad \leq
\frac{C}{\sqrt{n}}\int_{0}^{T}qt^{q-1}\ud t
=\frac{CT^q}{\sqrt{n}}.
\end{aligned}
\end{equation}

We next establish a uniform moment bound for the normalized
eigenvalues. Recall that
\[
Z_k(\xi)=\sum_{j=0}^{n-1}\xi_j
\exp\PP{\ii 2\pi jk/n}.
\]
By Rosenthal's inequality \cite{Rosenthal_1970}, applied separately to
the real and imaginary parts of $Z_k(\xi)$, for every
$p\geq 2$ such that $\Ex{\abs{\xi_0}^{p}}<\infty$, we have
\begin{align}
\Ex{\abs{Z_k(\xi)}^{p}}
&\leq C_p\CC{
\sum_{j=0}^{n-1}\Ex{\abs{\xi_j}^{p}}
+
\PP{\sum_{j=0}^{n-1}\Ex{\abs{\xi_j}^{2}}}^{p/2}
}
\nonumber\\
&=C_p\PP{
n\Ex{\abs{\xi_0}^{p}}+n^{p/2}
}
\nonumber\\
&\leq C_p' n^{p/2}\Ex{\abs{\xi_0}^{p}},
\label{eqn:expectation.Z.k}
\end{align}
where the last inequality follows from $p\geq 2$ and
$\Ex{\abs{\xi_0}^{2}}=1$. Hence,
\[
\Ex{\abs{\frac{Z_k(\xi)}{\sqrt{n}}}^{p}}
\leq C_p'\Ex{\abs{\xi_0}^{p}},
\]
uniformly over $0\leq k<n$.

Since the underlying random variables possess a finite 
absolute moment of order $2(q+\delta_q)$, applying Markov's 
inequality and \eqref{eqn:expectation.Z.k} with 
$p=q+\delta_q$ yields
\begin{align}
&\int_{T}^{\infty}qt^{q-1}
\Pr\PP{\abs{\frac{Z_k(\xi)}{\sqrt{n}}}>t}\ud t
\nonumber \leq
\int_{T}^{\infty}
\Ex{\abs{\frac{Z_k(\xi)}{\sqrt{n}}}^{q+\delta_q}}
\frac{qt^{q-1}}{t^{q+\delta_q}}\ud t
\nonumber\\
&\qquad \leq
qC_{q+\delta_q}'\Ex{\abs{\xi_0}^{q+\delta_q}}
\int_{T}^{\infty}\frac{1}{t^{1+\delta_q}}\ud t
\nonumber\\
&\qquad =
\frac{qC_{q+\delta_q}'\Ex{\abs{\xi_0}^{q+\delta_q}}}
{\delta_q T^{\delta_q}}.
\label{eqn:2(q+deltaq).T}
\end{align}

Similarly, the Gaussian contribution satisfies
\[
\int_{T}^{\infty}qt^{q-1}
\Pr\PP{\abs{Z}>t}\ud t
\leq
\frac{q\Ex{\abs{Z}^{q+\delta_q}}}
{\delta_q T^{\delta_q}}.
\]
Notice that, since $Z\sim N_2(0,\frac{1}{2}I_2)$,
\[
\Ex{\abs{Z}^{q+\delta_q}}
=\Gamma\PP{\frac{q+\delta_q}{2}+1}.
\]

Combining the estimates in \eqref{eqn:berry.essen.T} and
\eqref{eqn:2(q+deltaq).T}, together with the corresponding
Gaussian estimate, we obtain
\[
\abs{\Ex\PP{
\abs{\frac{Z_k(\xi)}{\sqrt{n}}}^{q}-\abs{Z}^{q}}}
\leq
\frac{CT^q}{\sqrt{n}}
+\frac{C_{q,\delta_q,\xi}}{T^{\delta_q}}.
\]
Choosing
$
T=n^{\frac{1}{2(q+\delta_q)}},
$
so as to balance the two contributions, we conclude that
\begin{align*}
\abs{\Ex\PP{
\abs{\frac{Z_k(\xi)}{\sqrt{n}}}^{q}-\abs{Z}^{q}}}
&\leq
Cn^{\frac{q}{2(q+\delta_q)}-\frac{1}{2}}
+
C_{q,\delta_q,\xi}
n^{-\frac{\delta_q}{2(q+\delta_q)}}\\
&\leq C_{q,\delta_q,\xi}'
n^{-\frac{\delta_q}{2(q+\delta_q)}},
\end{align*}
uniformly over all admissible frequencies $k$.
This completes the proof.
\end{proof}

\begin{lemma}[Gaussian approximation: cross moment]
\label{lem:gaussian.approx.cross.moment}
Under the assumptions of Theorem \ref{thm:circulant.demmel.q}, 
let
\[
Z_k(\xi)=\sum_{j=0}^{n-1}\xi_j\exp\PP{\ii 2\pi jk/n}.
\]
Let $Z_1$ and $Z_2$ be independent and identically distributed 
centered Gaussian random vectors in $\R^2$ with covariance 
matrix $\frac{1}{2}I_2$, where $I_2$ denotes the $2\times 2$ 
identity matrix. Then, uniformly over all integers 
$0<k<k'<n/2$, we have
\[
\abs{\Ex\PP{
\abs{\frac{Z_k(\xi)}{\sqrt{n}}}^q
\abs{\frac{Z_{k'}(\xi)}{\sqrt{n}}}^q
-\abs{Z_1}^q\abs{Z_2}^q
}}
=\operatorname{O}\PP{
n^{-\frac{\delta_q}{4(q+\delta_q)}}
},
\]
where the implicit constant depends only on $q$, $\delta_q$, 
and the distribution of $\xi_0$.
\end{lemma}

\begin{proof}
The proof follows the same strategy as that of 
Lemma~\ref{lem:gaussian.approx.first.moment}. Using the tail 
integral representation of the expectation, we obtain
\begin{align*}
& \abs{\Ex\PP{
\abs{\frac{Z_k(\xi)}{\sqrt{n}}}^q
\abs{\frac{Z_{k'}(\xi)}{\sqrt{n}}}^q
-\abs{Z_1}^q\abs{Z_2}^q
}}\\
&\quad =
\abs{\int_{0}^{\infty}qt^{q-1}
\CC{
\Pr\PP{
\abs{\frac{Z_k(\xi)}{\sqrt{n}}}
\abs{\frac{Z_{k'}(\xi)}{\sqrt{n}}}>t
}
-\Pr\PP{\abs{Z_1}\abs{Z_2}>t}
}\ud t}\\
&\quad \leq
\int_{0}^{T}qt^{q-1}
\abs{
\Pr\PP{
\abs{\frac{Z_k(\xi)}{\sqrt{n}}}
\abs{\frac{Z_{k'}(\xi)}{\sqrt{n}}}>t
}
-\Pr\PP{\abs{Z_1}\abs{Z_2}>t}
}\ud t\\
&\qquad +
\int_{T}^{\infty}qt^{q-1}
\CC{
\Pr\PP{
\abs{\frac{Z_k(\xi)}{\sqrt{n}}}
\abs{\frac{Z_{k'}(\xi)}{\sqrt{n}}}>t
}
+\Pr\PP{\abs{Z_1}\abs{Z_2}>t}
}\ud t,
\end{align*}
where the truncation parameter $T>0$ will be specified later.

By Theorem~\ref{thm:rate.cross.moment}, uniformly over all 
admissible pairs of frequencies $k,k'$, we have
\begin{equation}
\label{eqn:concentration.cross.moment}
\begin{aligned}
&\int_{0}^{T}qt^{q-1}
\abs{
\Pr\PP{
\abs{\frac{Z_k(\xi)}{\sqrt{n}}}
\abs{\frac{Z_{k'}(\xi)}{\sqrt{n}}}>t
}
-\Pr\PP{\abs{Z_1}\abs{Z_2}>t}
}\ud t\\
&\qquad \leq
\frac{C}{n^{1/4}}\int_{0}^{T}qt^{q-1}\ud t
=\frac{CT^q}{n^{1/4}},
\end{aligned}
\end{equation}
where $C>0$ is independent of $n$, $k$, and $k'$.

Recall that, by the independence of $Z_1$ and $Z_2$,
\[
\Ex\PP{\abs{Z_1}^q\abs{Z_2}^q}
=\Ex{\abs{Z_1}^q}\Ex{\abs{Z_2}^q}
=\PP{\Gamma\PP{\frac{q}{2}+1}}^2.
\]

Since the underlying random variables possess a finite 
absolute moment of order $2(q+\delta_q)$, the 
Cauchy--Schwarz inequality, together with the uniform 
moment bound established in \eqref{eqn:expectation.Z.k}, 
yields
\begin{align*}
&\Ex{\PP{
\abs{\frac{Z_k(\xi)}{\sqrt{n}}}
\abs{\frac{Z_{k'}(\xi)}{\sqrt{n}}}
}^{q+\delta_q}}\\
&\qquad\leq
\PP{\Ex{
\abs{\frac{Z_k(\xi)}{\sqrt{n}}}^{2(q+\delta_q)}
}}^{1/2}
\PP{\Ex{
\abs{\frac{Z_{k'}(\xi)}{\sqrt{n}}}^{2(q+\delta_q)}
}}^{1/2}\\
&\qquad\leq
C_{q,\delta_q}\Ex{\abs{\xi_0}^{2(q+\delta_q)}}.
\end{align*}

Consequently, by Markov's inequality,
\begin{align}
&\int_{T}^{\infty}qt^{q-1}
\Pr\PP{
\abs{\frac{Z_k(\xi)}{\sqrt{n}}}
\abs{\frac{Z_{k'}(\xi)}{\sqrt{n}}}>t
}\ud t \leq
\int_{T}^{\infty}
\Ex{\PP{
\abs{\frac{Z_k(\xi)}{\sqrt{n}}}
\abs{\frac{Z_{k'}(\xi)}{\sqrt{n}}}
}^{q+\delta_q}}
\frac{qt^{q-1}}{t^{q+\delta_q}}\ud t
\nonumber\\
&\qquad\leq
C_{q,\delta_q}\Ex{\abs{\xi_0}^{2(q+\delta_q)}}
\int_{T}^{\infty}\frac{q}{t^{1+\delta_q}}\ud t
\nonumber\\
&\qquad=
\frac{
qC_{q,\delta_q}\Ex{\abs{\xi_0}^{2(q+\delta_q)}}
}{
\delta_q T^{\delta_q}
}.
\label{eqn:tail.cross.moment}
\end{align}

The contribution involving $Z_1$ and $Z_2$ can be estimated 
analogously. Indeed, by Markov's inequality and the 
Cauchy--Schwarz inequality,
\begin{align*}
&\int_{T}^{\infty}qt^{q-1}
\Pr\PP{\abs{Z_1}\abs{Z_2}>t}\ud t \leq
\frac{q\Ex{\PP{\abs{Z_1}\abs{Z_2}}^{q+\delta_q}}}
{\delta_q T^{\delta_q}} \leq
\frac{q\Ex{\abs{Z_1}^{2(q+\delta_q)}}}
{\delta_q T^{\delta_q}}.
\end{align*}

Combining the estimates in 
\eqref{eqn:concentration.cross.moment} and 
\eqref{eqn:tail.cross.moment}, together with the corresponding 
Gaussian estimate, we obtain
\begin{align*}
&\abs{\Ex\PP{
\abs{\frac{Z_k(\xi)}{\sqrt{n}}}^q
\abs{\frac{Z_{k'}(\xi)}{\sqrt{n}}}^q
-\abs{Z_1}^q\abs{Z_2}^q
}}\\
&\qquad\leq
\frac{CT^q}{n^{1/4}}
+\frac{C_{q,\delta_q,\xi}}{T^{\delta_q}}.
\end{align*}

Choosing the truncation parameter
$
T=n^{\frac{1}{4(q+\delta_q)}},
$
so as to balance the two contributions, we conclude that
\begin{align*}
&\abs{\Ex\PP{
\abs{\frac{Z_k(\xi)}{\sqrt{n}}}^q
\abs{\frac{Z_{k'}(\xi)}{\sqrt{n}}}^q
-\abs{Z_1}^q\abs{Z_2}^q
}} \leq
Cn^{\frac{q}{4(q+\delta_q)}-\frac{1}{4}}
+C_{q,\delta_q,\xi}
n^{-\frac{\delta_q}{4(q+\delta_q)}}\\
&\qquad\leq
C_{q,\delta_q,\xi}'
n^{-\frac{\delta_q}{4(q+\delta_q)}},
\end{align*}
uniformly over all integers $0<k<k'<n/2$. This completes 
the proof.
\end{proof}

\subsection{Proof of Theorem~\ref{thm:velocidad.convergencia}}

To begin developing the tools needed, we adopt the following conventions. The positive constants $C_{\xi}$ and $c_{\xi}$ depend only on the distribution of $\xi_0$ and may vary from one occurrence to another. Other absolute constants are denoted by $C$ and $c$, and their values may also change from line to line. All logarithms are natural. For $x\in\R^d$, $\abs{x}$ denotes the Euclidean norm. On the torus $\mathbb{T}=\R/(2\pi\Z)$, we consider the normalized measure $\ud\mu(s)=\ud s/(2\pi)$, with $s\in[-\pi,\pi]$.

\subsubsection{Conjugate Frequencies and Scales}

We write,
\[
m=\left\lfloor \frac{n-1}{2} \right\rfloor,\quad M_{n,\xi}^{*} := \min_{1\leq k \leq m} \abs{Z_k(\xi)},\quad N_{n,\xi}(t) := \sum_{k=1}^{m} \indicator{\abs{Z_k(\xi)}\leq t}.
\]

The real-valued entries imply that $Z_{n-k}(\xi)=\overline{Z_k(\xi)}$. Consequently, the real frequencies $k=0$ and, when $n$ is even, $k=n/2$ have been excluded from $M_{n,\xi}^{*}$. We observe that
\begin{equation}
\label{eqn:conteo}
\LL{M_{n,\xi}^{*} > t} = \LL{N_{n,\xi}(t)=0}.
\end{equation}

In the Gaussian case, the random vectors $\PP{\Re(Z_k(g)),\Im(Z_k(g))}$, $1\leq k\leq m$, are independent and identically distributed according to $N(0,(n/2)I_2)$, where $I_2$ denotes the $2\times 2$ identity matrix. Consequently,
\begin{equation}
p_n(t):=\Pr\PP{\abs{Z_k(g)}\leq t} = 1-e^{-t^2/n},
\qquad
N_{n,g}(t)\sim\operatorname{Bin}(m,p_n(t)),
\end{equation}
where $\operatorname{Bin}(m,p_n(t))$ denotes the binomial distribution with parameters $m$ and $p_n(t)$.

The contributions from these frequencies are controlled by the Berry--Essen~\cite{Bentkus_2005} theorem. Note $Z_0(\xi) = \sum_{j}\xi_j$ y, when $n$ is even, $Z_{n/2}(\xi) = \sum_{j} (-1)^{j}\xi_j$. In the both cases, the variance of the sum is $n$, and the sum of the third absolute moments is $n\beta_3$. Thus,
\begin{equation}
\label{eqn:real}
\Pr\LL{\abs{Z_0}(\xi)\leq t} + \indicator{\mbox{$n$ is even}} \Pr\LL{\abs{Z_{n/2}(\xi)}\leq t} \leq C_{\xi} \frac{1+t}{\sqrt{n}}.
\end{equation}
The same estimation is valid for $g$.

Fix a constant $B>0$, which its value can be changed later. For all sufficiently large $n$, we define
\begin{equation}
\label{eqn:ordenes}
K:=\lceil B\log\log n\rceil, \quad L:= \lfloor n^{1/(16K)} \rfloor, \quad H:=L^{1/2}, \quad h:= L^{-1/4}, \quad \varepsilon := L^{-1/8}.
\end{equation}
We shall work simultaneously with $1\leq q \leq K$. The following hold:
\begin{equation}
\label{eq:scales-properties}
\begin{gathered}
K\leq m,\qquad L/K^r\longrightarrow\infty \quad(r>0\text{ fijo}),\\
\frac{L^{1/4}}{K\log n}\longrightarrow\infty, \qquad \frac{n}{K^3\log n}\longrightarrow\infty.
\end{gathered}
\end{equation}
In order to see them, we observe that $\log L = (\log n) / (16K)+\operatorname{O}(1)\rightarrow\infty$. 

\subsubsection{Analytical Tools}

\begin{lemma}[Characteristic function near the Origin] 
\label{lem:char}
Let $\phi(s)=\Ex{e^{is\xi_0}}$. There exist constants $a_{\xi}$ and $C_{\xi}<\infty$ such that, $\abs{s}\leq a_{\xi}$,
\begin{equation}
\abs{\phi(s)} \leq e^{-s^2/4},\qquad \abs{\phi(s) - e^{-s^2/2}} \leq C_{\xi} \abs{s}^3.
\end{equation}
\end{lemma}
\begin{proof}
By Taylor approximation and \eqref{third.moment},
\[
\phi(s) = 1 - \frac{1}{2}s^2 + R(s),\qquad \abs{R(s)} \leq \frac{1}{6}\beta_3\abs{s}^3.
\]

Comparing the approximation with $e^{-s^2/2}$ yields the second bound for $\abs{s}\leq 1$. Let $\xi'_0$ be an independent copy of $\xi_0$, and set $D=\xi_0-\xi'_0$. Then $\Ex{D^2}=2$, $\Ex{\abs{D}^3}\leq 8\beta_3$, and
\[
\abs{\phi(s)}^2 = \Ex{\cos(sD)} \leq 1-s^2+C\beta_3\abs{s}^3.
\]
By choosing $a_{\xi}$ sufficiently small, the right-hand side is bounded above by $1-s^2/2\leq e^{-s^2/2}$. The first bound follows.
\end{proof}

\begin{lemma}[Jackson Kernel and Product Approximation]
\label{lem:jackson.kernel}
For every integer $L\geq 2$, there exists a nonpositive trigonometric polynomial $J_L$ of degree at most $L$ such that
\begin{equation}
\label{eqn:nucleo.jackson}
\int_{\mathbb{T}} J_L \ud\mu = 1, \qquad \int_{-\pi}^{\pi} \abs{s} J_{L}(s) \ud\mu(s) \leq C/L.
\end{equation}
If $f:\mathbb{T}^q\to\R$ satisfies
\begin{equation}
\label{eqn:f.hypothesis}
\abs{f(\theta - y) - f(\theta)} \leq \sum_{l=1}^{q} b_l \abs{y_l},
\end{equation}
for some $b_l$, then the polynomial
\begin{equation}
P_f(\theta) = \int_{\mathbb{T}^q} f(\theta - y) \prod_{l=1}^q J_L(y_l) \ud \mu^q(y)
\end{equation}
has Fourier support in $\LL{ a\in\Z^q : \norm{a}_{\infty} \leq L}$ and
\begin{equation}
\label{eqn:error.f}
\norm{P_f - f }_{\infty} \leq (C/L) \sum_{l=1}^{q} b_l
\end{equation}
\end{lemma}

\begin{proof}
Following Jackson's construction \cite{jackson1912approximation}, 
we proceed as follows. First, observe that, for any integer 
$r\geq 1$, the geometric sum formula yields
\[
\sum_{j=0}^{r-1}e^{\ii js}
=e^{\ii(r-1)s/2}\frac{\sin(rs/2)}{\sin(s/2)}.
\]
Consequently,
\begin{align*}
\PP{\frac{\sin(rs/2)}{\sin(s/2)}}^2
 =\abs{\sum_{j=0}^{r-1}e^{\ii js}}^2 =\sum_{j,l=0}^{r-1}e^{\ii(j-l)s} =\sum_{k=-(r-1)}^{r-1}(r-\abs{k})e^{\ii ks}=r+2\sum_{k=1}^{r-1}(r-k)\cos(ks).
\end{align*}
Setting $r=\lfloor L/2\rfloor+1$, we define
\[
W_r(s):=\PP{\frac{\sin(rs/2)}{\sin(s/2)}}^4,
\qquad
J_L(s):=\frac{W_r(s)}{\int_{\mathbb{T}}W_r\ud\mu}.
\]
Observe that $W_r$ is a nonnegative trigonometric polynomial 
of degree $2(r-1)\leq L$. At the points $s\in 2\pi\Z$, 
the expression is understood by continuity, so that 
$W_r(s)=r^4$.

By the orthogonality of the complex exponential functions, 
the normalizing constant is given by
\[
\int_{\mathbb{T}}W_r(s)\ud\mu(s) =\int_{\mathbb{T}}
\CC{\sum_{k=-(r-1)}^{r-1}(r-\abs{k})e^{\ii ks}}^2
\ud\mu(s) =2\pi\sum_{k=-(r-1)}^{r-1}(r-\abs{k})^2 =\frac{2\pi}{3}r(2r^2+1).
\]
Moreover, since
\[
W_r(s)\leq C\min\LL{r^4,\abs{s}^{-4}},
\qquad s\in[-\pi,\pi],
\]
it follows that
\[
J_L(s)\leq C\min\LL{r,r^{-3}\abs{s}^{-4}}.
\]
Consequently,
\begin{align*}
\int_{-\pi}^{\pi}\abs{s}J_L(s)\ud\mu(s)
&\leq C\CC{
\int_{\abs{s}\leq 1/r}\abs{s}r\ud\mu(s)
+\int_{1/r<\abs{s}\leq\pi}
\abs{s}r^{-3}\abs{s}^{-4}\ud\mu(s)
} \leq\frac{C}{r}
\leq\frac{C}{L}.
\end{align*}

Now, let $f:\mathbb{T}^q\to\R$ be a function satisfying 
\eqref{eqn:f.hypothesis}. Define
\[
P_f(\theta):=
\int_{\mathbb{T}^q}f(\theta-y)
\prod_{l=1}^{q}J_L(y_l)\ud\mu^q(y).
\]
Since $J_L$ is a trigonometric polynomial of degree at most 
$L$, it admits the representation
\[
J_L(s)=\sum_{m=-L}^{L}c_m e^{\ii ms},
\qquad
c_m=\frac{1}{2\pi}
\int_{\mathbb{T}}J_L(s)e^{-\ii ms}\ud\mu(s).
\]
Hence, the product kernel
\[
K_L(y):=\prod_{l=1}^{q}J_L(y_l)
\]
can be written as
\[
K_L(y)=
\sum_{\substack{a\in\mathbb{Z}^q\\
\norm{a}_{\infty}\leq L}}
\PP{\prod_{l=1}^{q}c_{a_l}}e^{\ii a\cdot y}.
\]
Substituting this representation of $K_L$ into the definition 
of $P_f$, we obtain
\[
P_f(\theta)=
\sum_{\norm{a}_{\infty}\leq L}
\PP{\prod_{l=1}^{q}c_{a_l}}
\int_{\mathbb{T}^q}
f(\theta-y)e^{\ii a\cdot y}\ud\mu^q(y).
\]
Performing the change of variables $x=\theta-y$ and using 
the invariance of the measure on the torus, we obtain
\begin{align*}
\int_{\mathbb{T}^q}f(\theta-y)e^{\ii a\cdot y}
\ud\mu^q(y)
&=e^{\ii a\cdot\theta}
\int_{\mathbb{T}^q}f(x)e^{-\ii a\cdot x}\ud\mu^q(x)\\
&=e^{\ii a\cdot\theta}\hat{f}(a),
\end{align*}
where the Fourier transform is taken with respect to the 
unnormalized Lebesgue measure.

Thus, $P_f$ admits the representation
\[
P_f(\theta)=
\frac{1}{(2\pi)^q}
\sum_{\norm{a}_{\infty}\leq L}
\hat{f}(a)
\PP{\prod_{l=1}^{q}\widehat{J_L}(a_l)}
e^{\ii a\cdot\theta}.
\]
This shows that $P_f$ is a trigonometric polynomial whose 
Fourier support satisfies
\[
\supp\widehat{P_f}
\subset
\LL{a\in\Z^q:\norm{a}_{\infty}\leq L}.
\]

It remains to establish the approximation bound 
\eqref{eqn:error.f}. By the normalization of $J_L$,
\[
\int_{\mathbb{T}^q}K_L(y)\ud\mu^q(y)
=\prod_{l=1}^{q}\int_{\mathbb{T}}J_L\ud\mu
=1.
\]
Therefore,
\[
P_f(\theta)-f(\theta)
=\int_{\mathbb{T}^q}
\CC{f(\theta-y)-f(\theta)}
K_L(y)\ud\mu^q(y).
\]
Since $K_L\geq 0$, assumption \eqref{eqn:f.hypothesis} yields
\begin{align*}
\abs{P_f(\theta)-f(\theta)}
&\leq
\int_{\mathbb{T}^q}
\abs{f(\theta-y)-f(\theta)}
K_L(y)\ud\mu^q(y)\\
&\leq
\sum_{l=1}^{q}b_l
\int_{\mathbb{T}^q}
\abs{y_l}\prod_{j=1}^{q}J_L(y_j)\ud\mu^q(y).
\end{align*}
By Fubini's theorem and the first absolute moment estimate 
for $J_L$ established above, each integral satisfies
\[
\int_{\mathbb{T}^q}
\abs{y_l}\prod_{j=1}^{q}J_L(y_j)\ud\mu^q(y) =
\PP{\int_{\mathbb{T}}\abs{s}J_L(s)\ud\mu(s)}
\prod_{j\neq l}
\PP{\int_{\mathbb{T}}J_L\ud\mu} \leq\frac{C}{L}.
\]
Consequently, uniformly in $\theta\in\mathbb{T}^q$,
\[
\abs{P_f(\theta)-f(\theta)}
\leq\frac{C}{L}\sum_{l=1}^{q}b_l.
\]
Finally, taking the supremum over $\theta\in\mathbb{T}^q$, 
we obtain the desired approximation bound
\[
\norm{P_f-f}_{\infty}
\leq\frac{C}{L}\sum_{l=1}^{q}b_l.
\]
\end{proof}

\begin{lemma}
\label{lem:bessel.asintotico}
Let $J_0$ denote the Bessel function of the first kind 
of order zero. Then there exists an absolute constant 
$c>0$ such that
\[
\abs{J_0(x)} \leq 1-c\min\LL{x^2,1},
\qquad x\in\R.
\]
\end{lemma}

\begin{proof}
Using the integral representation of $J_0$ 
(see \cite{olver2010nist}),
\[
J_0(x)=\frac{1}{\pi}\int_{0}^{\pi}
\cos(x\sin\theta)\ud\theta,
\]
we immediately obtain $\abs{J_0(x)}\leq 1$ for every 
$x\in\R$. Moreover, observe that
\[
1-J_0(x)=\frac{1}{\pi}\int_{0}^{\pi}
\CC{1-\cos(x\sin\theta)}\ud\theta
\]
is nonnegative for every $x\in\R$. For any fixed $x\neq 0$, 
there are at most finitely many values of $\theta\in[0,\pi]$ 
for which $x\sin\theta\in 2\pi\Z$. Consequently,
\[
1-\cos(x\sin\theta)>0
\]
for almost every $\theta\in[0,\pi]$, and hence $J_0(x)<1$ 
whenever $x\neq 0$. Similarly, considering
\[
1+J_0(x)=\frac{1}{\pi}\int_{0}^{\pi}
\CC{1+\cos(x\sin\theta)}\ud\theta,
\]
we obtain $J_0(x)>-1$. Therefore,
\[
\abs{J_0(x)}<1,\qquad x\neq 0.
\]

On the other hand, since
\[
1-\frac{y^2}{2}\leq\cos(y)
\leq 1-\frac{y^2}{2}+\frac{y^4}{24}
\]
for every $y\in\R$, the integral representation of $J_0$ 
yields
\[
1-\frac{x^2}{4}\leq J_0(x)
\leq 1-\frac{x^2}{4}+\frac{x^4}{64}.
\]
These inequalities hold for every $x\in\R$. In particular, 
for $\abs{x}\leq 1$, we have $J_0(x)>0$, and thus
\[
\abs{J_0(x)}
\leq 1-\frac{x^2}{4}+\frac{x^4}{64}
\leq 1-\frac{15}{64}x^2.
\]

Furthermore, by a change of variables in the integral 
representation of $J_0$, we obtain
\[
J_0(x)=\frac{2}{\pi}\int_{0}^{1}
\frac{\cos(xt)}{\sqrt{1-t^2}}\ud t.
\]
Since $(1-t^2)^{-1/2}\in L^1((0,1))$, the 
Riemann--Lebesgue lemma implies that
\[
\lim_{\abs{x}\to\infty}\abs{J_0(x)}=0.
\]
Consequently, there exists $M>1$ such that
\[
\abs{J_0(x)}\leq\frac{1}{2},
\qquad \abs{x}\geq M.
\]

Moreover, by the continuity of $J_0$ and the strict inequality 
$\abs{J_0(x)}<1$ for $x\neq 0$, compactness yields
\[
\rho:=\max_{1\leq\abs{x}\leq M}\abs{J_0(x)}<1.
\]
Taking
\[
c:=\min\LL{\frac{15}{64},1-\rho,\frac{1}{2}}>0,
\]
and combining the estimates above, we conclude that
\[
\abs{J_0(x)}\leq 1-c\min\LL{x^2,1},
\qquad x\in\R.
\]
This completes the proof.
\end{proof}

\subsubsection{Short relations among frequencies}

Let $1\leq q\leq K$ and let $\mathbf{k}=(k_1,\ldots,k_q)$ 
be an ordered tuple of distinct elements of 
$\LL{1,\ldots,m}$. Define
\begin{align}
S_{\mathbf{k}}
&=(\Re Z_{k_1}(\xi),\Im Z_{k_1}(\xi),\ldots,
\Re Z_{k_q}(\xi),\Im Z_{k_q}(\xi)) \nonumber\\
&=\sum_{j=0}^{n-1}\xi_j v_j,
\label{eqn:small.frequencies}
\end{align}
where $v_j\in\R^{2q}$ denotes the vector consisting of the 
corresponding cosine and sine terms. By discrete orthogonality, 
we have
\begin{equation}
\label{eqn:v.properties}
\abs{v_j}=\sqrt{q},\quad
\sum_{j=0}^{n-1}v_jv_j^T=\frac{n}{2}I_{2q},\quad
\sum_{j=0}^{n-1}(u\cdot v_j)^2=\frac{n}{2}\abs{u}^2,
\end{equation}
for every $u\in\R^{2q}$.

Note that the tuple contains neither frequencies corresponding 
to real-valued eigenvalues nor pairs of conjugate frequencies. 
We now introduce the notion of a {\it regular tuple}.

\begin{definition}[Regular tuple]
A tuple $\mathbf{k}$ is said to be regular at scale $L$ if
\begin{equation}
a\cdot\mathbf{k}\not\equiv 0\pmod{n}
\qquad
\text{for every $a\in\Z^q\setminus\{0\}$ with 
$\norm{a}_\infty\leq L$.}
\end{equation}
\end{definition}

\begin{lemma}[Counting and quadrature]
The number of nonregular tuples is at most
\begin{equation}
\label{eqn:num.tuplas.no.regulares}
(3L)^q L n^{q-1}.
\end{equation}
Moreover, if $\mathbf{k}$ is regular at scale $L$ and $P$ 
is a trigonometric polynomial whose Fourier support is 
contained in $\LL{a\in\Z^q:\norm{a}_{\infty}\leq L}$, then
\begin{equation}
\label{eqn:cuadratura}
\frac{1}{n}\sum_{j=0}^{n-1}P(2\pi j\mathbf{k}/n)
=\int_{\mathbb{T}^q}P\ud\mu^q.
\end{equation}
\end{lemma}

\begin{proof}
For each nonzero vector $a$ in the box 
$\LL{a\in\Z^q:\norm{a}_{\infty}\leq L}$, choose an index 
$i$ such that $a_i\neq 0$. Once the remaining $q-1$ 
frequencies are fixed, the congruence
$a\cdot\mathbf{k}\equiv 0\pmod{n}$ has at most 
$\gcd(a_i,n)\leq L$ solutions for $k_i$. Since there are 
at most $n^{q-1}$ possible choices for the remaining 
frequencies and at most $(2L+1)^q\leq(3L)^q$ possible 
vectors $a$, the number of nonregular tuples is bounded by
\[
(3L)^q L n^{q-1}.
\]
This establishes the first assertion.

For the second assertion, write the trigonometric polynomial 
$P$ as
\[
P(\theta)=
\sum_{\substack{a\in\Z^q\\\norm{a}_{\infty}\leq L}}
\widehat{P}(a)e^{\ii a\cdot\theta}.
\]
By the geometric sum formula,
\[
\frac{1}{n}\sum_{j=0}^{n-1}
e^{2\pi\ii j(a\cdot\mathbf{k})/n}
=
\left\{
\begin{array}{ll}
1, & a\cdot\mathbf{k}\equiv 0\pmod{n},\\
0, & a\cdot\mathbf{k}\not\equiv 0\pmod{n}.
\end{array}
\right.
\]
Since $\mathbf{k}$ is regular at scale $L$, the only 
frequency vector $a$ in the Fourier support of $P$ for 
which $a\cdot\mathbf{k}\equiv 0\pmod{n}$ is $a=0$. 
Consequently, by the orthogonality of the complex 
exponentials with respect $\mu$, 
we obtain
\[
\frac{1}{n}\sum_{j=0}^{n-1}P(2\pi j\mathbf{k}/n)
=\widehat{P}(0)
=\int_{\mathbb{T}^q}P\ud\mu^q.
\]
This completes the proof.
\end{proof}

\begin{lemma}[Characteristic function of a regular tuple]
Let $\varphi_{\mathbf{k}}(u):=\Ex{e^{\ii u\cdot S_{\mathbf{k}}}}$. 
Then, for all sufficiently large $n$ and every regular tuple 
$\mathbf{k}$, the following estimates hold uniformly over 
$1\leq q\leq K$:
\begin{align}
\abs{\varphi_{\mathbf{k}}(u)-e^{-n\abs{u}^2/4}}
&\leq C_{\xi}n\sqrt{q}\abs{u}^3e^{-cn\abs{u}^2},
\quad \abs{u}\leq a_{\xi}/\sqrt{q},
\label{eqn:char.p1}\\
\abs{\varphi_{\mathbf{k}}(u)}
&\leq e^{-c_{\xi}n/q^2},
\quad a_{\xi}/\sqrt{q}\leq\abs{u}\leq H.
\label{eqn:char.p2}
\end{align}
The first estimate also holds for nonregular tuples.
\end{lemma}

\begin{proof}
By independence, we have
$
\varphi_{\mathbf{k}}(u)
=\prod_{j=0}^{n-1}\varphi(u\cdot v_j),
$
where $\varphi$ denotes the characteristic function of $\xi_0$.

For the first region, since $\sqrt{q}\abs{u}\leq a_{\xi}$,
we have $\abs{u\cdot v_j}\leq a_{\xi}$ for every $j$.
Using the local estimates for $\varphi$,
\eqref{eqn:v.properties}, and the telescoping product identity,
we obtain
\begin{align*}
&\abs{
\prod_{j=0}^{n-1}\varphi(u\cdot v_j)
-e^{-n\abs{u}^2/4}} =
\abs{
\prod_{j=0}^{n-1}\varphi(u\cdot v_j)
-\prod_{j=0}^{n-1}e^{-(u\cdot v_j)^2/2}
}\\
&\quad\leq
\sum_{j=0}^{n-1}
\abs{\varphi(u\cdot v_j)-e^{-(u\cdot v_j)^2/2}}
\prod_{l<j}\abs{\varphi(u\cdot v_l)}
\prod_{l>j}e^{-(u\cdot v_l)^2/2}\\
&\quad\leq
C_{\xi}\sum_{j=0}^{n-1}\abs{u\cdot v_j}^3
\exp\PP{
-\frac{1}{4}\sum_{l\neq j}\abs{u\cdot v_l}^2
}.
\end{align*}
Observe that, for $n\geq 4q$, it follows from
\eqref{eqn:v.properties} that
\[
\sum_{l\neq j}\abs{u\cdot v_l}^2
=\frac{n}{2}\abs{u}^2-\abs{u\cdot v_j}^2
\geq\PP{\frac{n}{2}-q}\abs{u}^2
\geq\frac{n}{4}\abs{u}^2.
\]
On the other hand, again by \eqref{eqn:v.properties},
\[
\sum_{j=0}^{n-1}\abs{u\cdot v_j}^3
\leq
\sqrt{q}\abs{u}
\sum_{j=0}^{n-1}\abs{u\cdot v_j}^2
=\frac{n}{2}\sqrt{q}\abs{u}^3.
\]
Combining these estimates, we obtain
\[
\abs{\varphi_{\mathbf{k}}(u)-e^{-n\abs{u}^2/4}}
\leq
C_{\xi}n\sqrt{q}\abs{u}^3e^{-cn\abs{u}^2},
\]
which establishes \eqref{eqn:char.p1}. Notice that the
regularity of $\mathbf{k}$ has not been used in this argument.

We now turn to the second region. Set
\[
r_l:=\sqrt{u_{2l-1}^2+u_{2l}^2},
\qquad l=1,\ldots,q,
\]
and define
\[
H_u(\theta):=
1-\abs{
\varphi\PP{
\sum_{l=1}^{q}
\PP{u_{2l-1}\cos\theta_l+u_{2l}\sin\theta_l}
}
}^2.
\]
Recall that the Bessel function $J_0$ considered in
Lemma~\ref{lem:bessel.asintotico} admits the integral
representation
\[
J_0(x)=\int_{\mathbb{T}}e^{\ii x\cos\theta}\ud\mu(\theta).
\]

Let $\xi_0'$ be an independent copy of $\xi_0$ and set
$D:=\xi_0-\xi_0'$. By the symmetrization identity
\[
\abs{\varphi(t)}^2=\Ex{e^{\ii tD}},
\]
the integral representation of $J_0$, the translation
invariance of $\mu$, and Fubini's theorem, we obtain
\begin{align}
\int_{\mathbb{T}^q}H_u(\theta)\ud\mu^q(\theta)
&=
1-\Ex{
\int_{\mathbb{T}^q}
\prod_{l=1}^{q}
e^{\ii D(u_{2l-1}\cos\theta_l+u_{2l}\sin\theta_l)}
\ud\mu^q(\theta)
}
\nonumber\\
&=
1-\Ex{
\prod_{l=1}^{q}
\int_{\mathbb{T}}
e^{\ii D(u_{2l-1}\cos\theta_l+u_{2l}\sin\theta_l)}
\ud\mu(\theta_l)
}
\nonumber\\
&=
1-\Ex{\prod_{l=1}^{q}J_0(r_lD)}.
\label{eqn:mean.H_u}
\end{align}

Since $\Ex{D^2}=2$, there exist constants $a,b,p>0$ such that
\[
\Pr\PP{a\leq\abs{D}\leq b}\geq p.
\]
Furthermore, since
\[
\sum_{l=1}^{q}r_l^2=\abs{u}^2,
\]
there exists an index $l_*$ such that
$r_{l_*}\geq\abs{u}/\sqrt{q}$.
By Lemma~\ref{lem:bessel.asintotico}, and using the fact that
$J_0$ is real-valued and bounded in absolute value by one,
we have
\begin{align*}
1-\prod_{l=1}^{q}J_0(r_lD)
&\geq
1-\abs{\prod_{l=1}^{q}J_0(r_lD)}\\
&\geq 1-\abs{J_0(r_{l_*}D)}\\
&\geq c\min\LL{r_{l_*}^2D^2,1}.
\end{align*}
Consequently, restricting the expectation to the event
$\LL{a\leq\abs{D}\leq b}$, we obtain
\begin{equation}
\int_{\mathbb{T}^q}H_u(\theta)\ud\mu^q(\theta)
\geq c_{\xi}\min\LL{\abs{u}^2/q,1}.
\end{equation}
In particular, whenever $\abs{u}\geq a_{\xi}/\sqrt{q}$,
the right-hand side is bounded below by $c_{\xi}/q^2$,
after adjusting the constant $c_{\xi}$.

We next approximate $H_u$ by a trigonometric polynomial.
Recall that
\[
\abs{\varphi(s)-\varphi(t)}
\leq\Ex{\abs{\xi_0}}\abs{s-t}.
\]
Setting
\[
S(\theta):=
\sum_{l=1}^{q}
\PP{u_{2l-1}\cos\theta_l+u_{2l}\sin\theta_l},
\]
we obtain
\begin{align*}
&\abs{H_u(\theta-y)-H_u(\theta)}\\
&\quad=
\PP{
\abs{\varphi(S(\theta-y))}
+\abs{\varphi(S(\theta))}
}
\abs{
\abs{\varphi(S(\theta-y))}
-\abs{\varphi(S(\theta))}
}\\
&\quad\leq
2\abs{\varphi(S(\theta-y))-\varphi(S(\theta))}\\
&\quad\leq
2\Ex{\abs{\xi_0}}
\abs{S(\theta-y)-S(\theta)}\\
&\quad\leq
2\Ex{\abs{\xi_0}}
\sum_{l=1}^{q}r_l\abs{y_l}.
\end{align*}
Applying Lemma~\ref{lem:jackson.kernel} to $H_u$, we define
\begin{equation}
P_u(\theta):=
\int_{\mathbb{T}^q}
H_u(\theta-y)
\prod_{l=1}^{q}J_L(y_l)\ud\mu^q(y).
\end{equation}
For each fixed $u$, the function $P_u$ is a trigonometric
polynomial in $\theta$ and admits the Fourier expansion
\[
P_u(\theta)=
\sum_{\norm{a}_{\infty}\leq L}
c_a(u)e^{\ii a\cdot\theta}.
\]
By \eqref{eqn:error.f}, the Cauchy--Schwarz inequality,
and the fact that $\Ex{\abs{\xi_0}}\leq 1$, we have
\begin{equation}
\label{eqn:approx.H_u}
\norm{P_u-H_u}_{\infty}
\leq\frac{C}{L}\sum_{l=1}^{q}r_l
\leq C\frac{\sqrt{q}\abs{u}}{L}.
\end{equation}

Since convolution with the normalized Jackson kernel
preserves the integral, we have
\[
\int_{\mathbb{T}^q}P_u(\theta)\ud\mu^q(\theta)
=
\int_{\mathbb{T}^q}H_u(\theta)\ud\mu^q(\theta).
\]
Consequently, by the exact quadrature formula
\eqref{eqn:cuadratura} and the approximation bound
\eqref{eqn:approx.H_u}, the discrete average of
$H_u(2\pi j\mathbf{k}/n)$ differs from its integral by
at most $C\sqrt{q}\abs{u}/L$. More precisely,
\begin{align*}
&\abs{
\frac{1}{n}\sum_{j=0}^{n-1}
H_u(2\pi j\mathbf{k}/n)
-\int_{\mathbb{T}^q}H_u(\theta)\ud\mu^q(\theta)
}\\
&\quad\leq
\abs{
\frac{1}{n}\sum_{j=0}^{n-1}
H_u(2\pi j\mathbf{k}/n)
-\frac{1}{n}\sum_{j=0}^{n-1}
P_u(2\pi j\mathbf{k}/n)
}\\
&\qquad\quad +
\abs{
\frac{1}{n}\sum_{j=0}^{n-1}
P_u(2\pi j\mathbf{k}/n)
-\int_{\mathbb{T}^q}P_u(\theta)\ud\mu^q(\theta)
}\\
&\quad\leq C\frac{\sqrt{q}\abs{u}}{L}.
\end{align*}
For $\abs{u}\leq H=L^{1/2}$, this error is bounded above by
\[
C\frac{\sqrt{q}}{L^{1/2}}
\leq\frac{c_{\xi}}{2q^2},
\]
for all sufficiently large $n$, uniformly over $q\leq K$,
by \eqref{eq:scales-properties}. Hence, whenever
$a_{\xi}/\sqrt{q}\leq\abs{u}\leq H$, we obtain
\[
\frac{1}{n}\sum_{j=0}^{n-1}
H_u(2\pi j\mathbf{k}/n)
\geq\frac{c_{\xi}}{2q^2}.
\]

Finally, by independence and the elementary inequality
$1-x\leq e^{-x}$, we conclude that
\begin{align*}
\abs{\varphi_{\mathbf{k}}(u)}^2
&=
\prod_{j=0}^{n-1}
\CC{1-H_u(2\pi j\mathbf{k}/n)} \leq
\exp\PP{
-\sum_{j=0}^{n-1}H_u(2\pi j\mathbf{k}/n)
}\\
&\leq
\exp\PP{-\frac{c_{\xi}n}{2q^2}}.
\end{align*}
Taking square roots and adjusting the constant $c_{\xi}$,
we obtain
\[
\abs{\varphi_{\mathbf{k}}(u)}
\leq e^{-c_{\xi}n/q^2},
\qquad
a_{\xi}/\sqrt{q}\leq\abs{u}\leq H,
\]
which establishes \eqref{eqn:char.p2} and completes the proof.
\end{proof}

\subsubsection{Local probability estimates}

Let $D_t\subset\R^{2q}$ denote the Cartesian product of $q$ 
closed disks of radius $t$ centered at the origin, and let
\[
Q_{\mathbf{k}}(t):=\Pr\PP{S_{\mathbf{k}}\in D_t}
\]
denote the corresponding joint probability.

\begin{lemma}[Concentration bound for all tuples]
For every tuple $\mathbf{k}$ of distinct admissible 
frequencies and every $t\geq 0$, we have
\begin{equation}
\label{eqn:concetration.tuplas}
Q_{\mathbf{k}}(t)
\leq n^{-q}\exp\LL{C_{\xi}q\log(q+2)}(1+t)^{2q}.
\end{equation}
\end{lemma}

\begin{proof}
Set $d=2q$ and choose $R=C_{\xi}q(1+t)$, with $C_{\xi}$ 
sufficiently large. Consider the function
\[
W_R(x):=\prod_{a=1}^{d}
\PP{\frac{\sin(x_a/R)}{x_a/R}}^2,
\]
where each factor is understood by continuity at $x_a=0$.
The function $W_R$ is nonnegative and bounded below by 
$c^d$ on $[-t,t]^d$, for some absolute constant $c>0$.

Under the Fourier transform convention
\[
\widehat{f}(u)=\int_{\R^d}e^{\ii u\cdot x}f(x)\ud x,
\]
the Fourier transform of $W_R$ is supported in 
$[-2/R,2/R]^d$ and satisfies
\[
\abs{\widehat{W_R}(u)}\leq (CR)^d.
\]
For every $u$ in this support, we have
\[
\abs{u\cdot v_j}
\leq\norm{u}_1
\leq\frac{4q}{R}
\leq a_{\xi}.
\]
Using the local bound for the characteristic function 
$\varphi$, together with \eqref{eqn:v.properties}, we obtain
\[
\abs{\varphi_{\mathbf{k}}(u)}
=\prod_{j=0}^{n-1}\abs{\varphi(u\cdot v_j)}
\leq
\exp\PP{-\frac{1}{4}
\sum_{j=0}^{n-1}(u\cdot v_j)^2}
=e^{-n\abs{u}^2/8}.
\]

Observe that, for every $x\in\R^d$,
\[
\mathds{1}_{D_t}(x)\leq c^{-d}W_R(x).
\]
Indeed, since $D_t\subseteq[-t,t]^d$, the right-hand side 
is at least one on $D_t$, whereas outside $D_t$ the 
inequality follows from the nonnegativity of $W_R$.

Applying the Fourier inversion formula to $W_R$ and 
using Fubini's theorem, we obtain
\begin{align*}
Q_{\mathbf{k}}(t)
&=\Ex{\mathds{1}_{D_t}(S_{\mathbf{k}})}
\leq c^{-d}\Ex{W_R(S_{\mathbf{k}})}\\
&=\frac{c^{-d}}{(2\pi)^d}
\int_{\R^d}\widehat{W_R}(u)
\varphi_{\mathbf{k}}(-u)\ud u\\
&\leq (CR)^d
\int_{\R^d}e^{-n\abs{u}^2/8}\ud u\\
&\leq n^{-q}(C_{\xi}q)^{2q}(1+t)^{2q}.
\end{align*}
By choosing the constant $C_{\xi}$ in 
$\exp\LL{C_{\xi}q\log(q+2)}$ sufficiently large, the 
factor $(C_{\xi}q)^{2q}$ can be absorbed into this 
exponential term. Consequently,
\[
Q_{\mathbf{k}}(t)
\leq n^{-q}
\exp\LL{C_{\xi}q\log(q+2)}(1+t)^{2q},
\]
as desired.

It is worth emphasizing that neither the existence of a 
density for the underlying random variables nor the 
arithmetic regularity of the tuple $\mathbf{k}$ is required 
in this argument.
\end{proof}

\begin{lemma}[Local comparison for a regular tuple]
\label{lem:local.tupla.regular}
With the choice of scales specified in \eqref{eqn:ordenes}, 
for all sufficiently large $n$, every regular tuple 
$\mathbf{k}$, and every $t\geq 0$, we have
\begin{equation}
\label{eqn:aprox}
\abs{Q_{\mathbf{k}}(t)-p_n(t)^q}
\leq n^{-q}\exp\PP{C_{\xi}q\log(q+2)}
(1+t)^{2q}(\varepsilon+n^{-1/2}),
\quad 1\leq q\leq K.
\end{equation}
\end{lemma}

\begin{proof}
\noindent
{\it Density comparison after Gaussian smoothing.}
Let $G\sim N(0,I_{2q})$ be independent of $S_{\mathbf{k}}$, 
and let $f_h$ denote the density of $S_{\mathbf{k}}+hG$. 
Let $\gamma_{n,h}$ denote the density of 
$N(0,(n/2+h^2)I_{2q})$. By the Fourier inversion formula,
\begin{equation}
\label{eqn:diff.density}
\norm{f_h-\gamma_{n,h}}_{\infty}
\leq (2\pi)^{-2q}
\int_{\R^{2q}}
\abs{\varphi_{\mathbf{k}}(u)-e^{-n\abs{u}^2/4}}
e^{-h^2\abs{u}^2/2}\ud u.
\end{equation}

We split the integral into three regions. In the region
$\abs{u}\leq a_{\xi}/\sqrt{q}$, estimate 
\eqref{eqn:char.p1}, together with the identity
\[
\int_{\R^{2q}}\abs{u}^3e^{-cn\abs{u}^2}\ud u
=
\frac{\pi^q\Gamma(q+3/2)}
{\Gamma(q)(cn)^{q+3/2}},
\]
yields a contribution bounded above by
\[
C_{\xi}^q q^2 n^{-q-1/2}.
\]
Here, we have used the estimate
$\Gamma(q+3/2)/\Gamma(q)\leq Cq^{3/2}$.

In the intermediate region
$a_{\xi}/\sqrt{q}\leq\abs{u}\leq H$, 
estimate \eqref{eqn:char.p2} and the corresponding Gaussian 
bound yield a contribution bounded above by
\[
C^q L^q e^{-c_{\xi}n/q^2}.
\]

Finally, in the region $\abs{u}>H$, we use the elementary 
bound $\abs{\varphi_{\mathbf{k}}(u)}\leq 1$ and observe that
\begin{align*}
\int_{\abs{u}>H}e^{-h^2\abs{u}^2/2}\ud u
&\leq e^{-h^2H^2/4}
\int_{\R^{2q}}e^{-h^2\abs{u}^2/4}\ud u\\
&\leq C^q h^{-2q}e^{-h^2H^2/4}\\
&=C^q L^{q/2}e^{-L^{1/2}/4}.
\end{align*}

To justify the uniformity of these estimates as $q$ increases, 
we explicitly note that
\begin{align}
n^{2K}(C_{\xi})^K L^K 
e^{-c_{\xi}n/K^2}
&\longrightarrow 0,
\nonumber\\
n^{2K}(C_{\xi})^K L^{K/2}
e^{-c_{\xi}L^{1/2}}
&\longrightarrow 0.
\nonumber
\end{align}
Both limits follow from \eqref{eq:scales-properties} by 
taking logarithms. Consequently, for all sufficiently large 
$n$, the two remainder terms are bounded above by $n^{-2K}$, 
uniformly over $1\leq q\leq K$.

The density of the Gaussian random vector without the 
additional smoothing term is given by
\[
\gamma_{n,q}(x)=(\pi n)^{-q}e^{-\abs{x}^2/n}.
\]
By differentiating the Gaussian density with respect to its 
scale parameter, and applying the mean value theorem between 
$n$ and $n+2h^2$, we obtain
\[
\norm{\gamma_{n,h}-\gamma_{n,q}}_{\infty}
\leq C^q qh^2 n^{-q-1}.
\]
Combining the preceding estimates and increasing $C_{\xi}$ 
if necessary, we conclude that
\begin{equation}
\label{eqn:error.density}
\norm{f_h-\gamma_{n,q}}_{\infty}
\leq
\exp\CC{C_{\xi}q\log(q+2)}n^{-q-1/2}.
\end{equation}

\medskip
\noindent
{\it Removal of the smoothing noise at the local scale.}
Write $G$ as a collection of $q$ two-dimensional blocks 
$G_l\in\R^2$. By the Gaussian radial tail formula and the 
union bound,
\begin{equation}
\label{eqn:max.guassian}
\Pr\PP{\max_{1\leq l\leq q}\abs{hG_l}>\varepsilon}
\leq qe^{-\varepsilon^2/(2h^2)}
=qe^{-L^{1/4}/2}
\leq n^{-2K},
\end{equation}
for all sufficiently large $n$. The last inequality again 
holds uniformly over $1\leq q\leq K$, since
\[
\frac{L^{1/4}}{K\log n}\longrightarrow\infty.
\]

On the complement of this event, if $S_{\mathbf{k}}\in D_t$, 
then $S_{\mathbf{k}}+hG\in D_{t+\varepsilon}$. Conversely, 
if $S_{\mathbf{k}}+hG\in D_{t-\varepsilon}$ and 
$t\geq\varepsilon$, then $S_{\mathbf{k}}\in D_t$. When 
$t<\varepsilon$, we simply use the trivial lower bound 
$Q_{\mathbf{k}}(t)\geq 0$. Consequently,
\begin{align*}
\mathds{1}_{\LL{t\geq\varepsilon}}
\Pr\PP{S_{\mathbf{k}}+hG\in D_{t-\varepsilon}}
-n^{-2K} \leq Q_{\mathbf{k}}(t) \leq
\Pr\PP{S_{\mathbf{k}}+hG\in D_{t+\varepsilon}}
+n^{-2K},
\end{align*}
where the first probability is considered only when 
$t\geq\varepsilon$.

By \eqref{eqn:error.density}, the error incurred when 
integrating the difference $f_h-\gamma_{n,q}$ over 
$D_{t+\varepsilon}$ is bounded above by
\begin{align*}
\abs{\int_{D_{t+\varepsilon}}
\PP{f_h(x)-\gamma_{n,q}(x)}\ud x} & \leq
\pi^q(t+\varepsilon)^{2q}
\exp\PP{C_{\xi}q\log(q+2)}n^{-q-1/2}\\
& \leq
n^{-q-1/2}
\exp\PP{C_{\xi}q\log(q+2)}(1+t)^{2q},
\end{align*}
where the last inequality follows from $\varepsilon\leq 1$,
after adjusting the constant $C_{\xi}$. The same estimate 
holds for the integral over $D_{t-\varepsilon}$ whenever 
$t\geq\varepsilon$.

For the Gaussian random vector without the smoothing noise,
we have
\[
\int_{D_t}\gamma_{n,q}(x)\ud x=p_n(t)^q,
\]
where $p_n(t)=1-e^{-t^2/n}$. Moreover, for $s\geq 0$,
\[
\frac{\ud}{\ud s}p_n(s)^q = qp_n(s)^{q-1}\frac{2s}{n}e^{-s^2/n} \leq\frac{2q}{n^q}s^{2q-1},
\]
where we have used the inequality $1-e^{-x}\leq x$ for 
$x\geq 0$.

Consequently, replacing the radius $t$ by $t+\varepsilon$ 
or, when $t\geq\varepsilon$, by $t-\varepsilon$, introduces 
an error bounded above by
\[
\frac{Cq\varepsilon}{n^q}(1+t)^{2q}.
\]
The same bound applies to the lower estimate when 
$t<\varepsilon$, since
\[
p_n(t)^q
\leq n^{-q}t^{2q}
\leq n^{-q}\varepsilon^{2q}
\leq n^{-q}\varepsilon.
\]

Finally, since
\[
n^{-2K}\leq n^{-q-1/2},
\qquad 1\leq q\leq K,
\]
the error arising from \eqref{eqn:max.guassian} can also be 
absorbed into the density approximation error. Combining 
all the preceding estimates and increasing $C_{\xi}$ 
if necessary, we obtain
\[
\abs{Q_{\mathbf{k}}(t)-p_n(t)^q}
\leq
n^{-q}\exp\PP{C_{\xi}q\log(q+2)}
(1+t)^{2q}(\varepsilon+n^{-1/2}),
\]
uniformly over all regular tuples $\mathbf{k}$, 
$1\leq q\leq K$, and $t\geq 0$. This establishes 
\eqref{eqn:aprox} and completes the proof.
\end{proof}

\subsubsection{Factorial moments and Bonferroni inequalities}

Define
\[
a_{q,\xi}(t):=\Ex{\binom{N_{n,\xi}(t)}{q}},
\qquad
a_{q,g}(t):=\binom{m}{q}p_n(t)^q.
\]
The factorial moments can be expressed in terms of sums 
of joint probabilities. More precisely,
\[
a_{q,\xi}(t)
=\frac{1}{q!}
\sum_{\substack{
k_1,\ldots,k_q\in\LL{1,\ldots,m}\\
\text{all distinct}
}}
Q_{\mathbf{k}}(t).
\]

\begin{lemma}[Comparison of factorial moments]
For every $0\leq t\leq \sqrt{K}$, we have
\begin{equation}
\label{eqn:mom.factorail}
\sum_{q=1}^{K}\abs{a_{q,\xi}(t)-a_{q,g}(t)}
\leq E_n,
\end{equation}
where, for a sufficiently large constant $C_{\xi}>0$,
\begin{equation}
\label{eqn:E_n}
E_n:=e^{C_{\xi}K\log(K+2)}
\PP{n^{-1/(128K)}+n^{-1/2}+n^{-7/8}}.
\end{equation}
\end{lemma}

\begin{proof}
For regular tuples, we apply 
Lemma~\ref{lem:local.tupla.regular}. Since there are at most 
$n^q$ ordered tuples, we may discard the factor $1/q!$ 
when deriving an upper bound. For nonregular tuples, we 
combine the estimates in \eqref{eqn:num.tuplas.no.regulares} 
and \eqref{eqn:concetration.tuplas}, noting that the 
corresponding Gaussian probability also satisfies
$p_n(t)^q\leq (t^2/n)^q$. Consequently,
\[
\abs{a_{q,\xi}(t)-a_{q,g}(t)}
\leq
\exp\PP{C_{\xi}q\log(q+2)}
(1+t)^{2q}
\PP{\varepsilon+n^{-1/2}+\frac{L^{q+1}}{n}},
\]
where the factor $3^q$ has been absorbed into 
$\exp\PP{C_{\xi}q\log(q+2)}$ by increasing $C_{\xi}$ 
if necessary.

Since $q+1\leq 2K$ and $L\leq n^{1/(16K)}$, we have
\[
\frac{L^{q+1}}{n}\leq n^{-7/8}.
\]
Furthermore, for $0\leq t\leq\sqrt{K}$, the sum of the 
factors $\exp\CC{C_{\xi}q\log(q+2)}(1+t)^{2q}$ over 
$1\leq q\leq K$ is bounded above by
\[
\sum_{q=1}^{K}
\exp\CC{C_{\xi}q\log(q+2)}(1+t)^{2q}
\leq \exp\CC{C_{\xi}K\log(K+2)},
\]
after increasing the constant $C_{\xi}$ if necessary.

Finally, since $L\geq \frac{1}{2}n^{1/(16K)}$ for all 
sufficiently large $n$, it follows that
\[
\varepsilon=L^{-1/8}
\leq 2^{1/8}n^{-1/(128K)}.
\]
Combining the preceding estimates and absorbing the 
factor $2^{1/8}$ into the exponential prefactor, we obtain
\[
\sum_{q=1}^{K}\abs{a_{q,\xi}(t)-a_{q,g}(t)}
\leq
e^{C_{\xi}K\log(K+2)}
\PP{n^{-1/(128K)}+n^{-1/2}+n^{-7/8}},
\]
uniformly over $0\leq t\leq\sqrt{K}$. This completes 
the proof.
\end{proof}

\begin{lemma}[Bonferroni truncation]
Let $N$ be a nonnegative integer-valued random variable. 
Then, for every integer $K\geq 1$,
\begin{equation}
\label{eqn:bonferroni}
\abs{
\Pr\PP{N=0}
-\sum_{q=0}^{K-1}(-1)^q\Ex{\binom{N}{q}}
}
\leq \Ex{\binom{N}{K}},
\end{equation}
provided that $\Ex{\binom{N}{K}}<\infty$.
\end{lemma}

\begin{proof}
For any integer $\nu\geq 1$, we have the identity
\[
\sum_{q=0}^{K-1}(-1)^q\binom{\nu}{q}
=(-1)^{K-1}\binom{\nu-1}{K-1},
\]
with the usual convention that a binomial coefficient is zero 
whenever its lower index exceeds its upper index. If $\nu\geq K$, the absolute value of the right-hand side 
is bounded above by $\binom{\nu}{K}$, whereas if 
$1\leq\nu<K$, both binomial coefficients vanish. 
For $\nu=0$, the alternating sum is equal to one. 
Consequently, for every nonnegative integer $\nu$,
\[
\abs{
\mathds{1}_{\LL{\nu=0}}
-\sum_{q=0}^{K-1}(-1)^q\binom{\nu}{q}
}
\leq\binom{\nu}{K}.
\]
Taking $\nu=N$, passing to expectations, and applying 
the triangle inequality yields \eqref{eqn:bonferroni}.
\end{proof}

Applying \eqref{eqn:bonferroni} to $N_{n,\xi}(t)$ and 
$N_{n,g}(t)$, and observing that
\[
a_{K,\xi}(t)\leq a_{K,g}(t)
+\abs{a_{K,\xi}(t)-a_{K,g}(t)},
\]
we deduce from \eqref{eqn:mom.factorail} that
\begin{equation}
\label{eqn:xi.gaussian}
\abs{
\Pr\PP{N_{n,\xi}(t)=0}
-\Pr\PP{N_{n,g}(t)=0}
}
\leq E_n+2a_{K,g}(t),
\quad 0\leq t\leq\sqrt{K}.
\end{equation}

Set $T=\sqrt{K}/4$. Using the inequalities 
$mp_n(t)\leq t^2/2$ and $K!\geq(K/e)^K$, we obtain
\begin{equation}
\label{eqn:factorial.gaussiano}
a_{K,g}(t)
\leq\frac{(t^2/2)^K}{K!}
\leq(e/32)^K,
\quad 0\leq t\leq T.
\end{equation}

\subsubsection{Proof of Theorem \ref{thm:velocidad.convergencia}}

Fix $A>0$ and choose $B=128(A+1)$ in \eqref{eqn:ordenes}. 
For $0\leq t\leq T$, combining \eqref{eqn:real}, 
\eqref{eqn:conteo}, \eqref{eqn:xi.gaussian}, and 
\eqref{eqn:factorial.gaussiano}, we obtain
\begin{equation}
\label{eqn:minimo.cota}
\abs{
\Pr\PP{M_{n,\xi}\leq t}
-\Pr\PP{M_{n,g}\leq t}
}
\leq E_n+2(e/32)^K
+C_{\xi}(1+\sqrt{K})n^{-1/2}.
\end{equation}

To control the remaining range of thresholds, we estimate 
the tail probabilities at $T$. In the Gaussian case,
\begin{equation}
\label{eqn:min.*.guassiano}
\Pr\PP{M_{n,g}^{*}>T}
=(1-p_n(T))^m
=e^{-mT^2/n}
\leq e^{-K/64},
\end{equation}
since $m/n\geq 1/4$ for $n\geq 4$.

Applying \eqref{eqn:xi.gaussian} at $t=T$, together with
\eqref{eqn:factorial.gaussiano}, yields
\[
\Pr\PP{M_{n,\xi}^{*}>T}
\leq e^{-K/64}+E_n+2(e/32)^K.
\]
For $t>T$, the absolute difference between the distribution 
functions of the full minima is bounded above by the sum 
of their respective tail probabilities at $t$, which in 
turn is bounded above by the sum of the corresponding 
tail probabilities of the restricted minima at $T$. 
Consequently, combining these estimates with 
\eqref{eqn:minimo.cota}, and noting that 
$(e/32)^K\leq e^{-K/64}$, we obtain
\begin{equation}
\label{eqn:delta}
\Delta_n
\leq C_{\xi}\PP{
E_n+e^{-K/64}+(1+\sqrt{K})n^{-1/2}
}.
\end{equation}

By our choice of $K$ and $B$, we have
\[
e^{-K/64}
=\operatorname{O}\PP{(\log n)^{-2(A+1)}},
\]
whereas
\[
(1+\sqrt{K})n^{-1/2}
=\operatorname{o}\PP{(\log n)^{-A}}.
\]
Regarding the first term in \eqref{eqn:E_n}, observe that
\begin{equation}
\label{eqn:primer.termino.E_n}
\log\PP{
e^{C_{\xi}K\log(K+2)}n^{-1/(128K)}
}
=
C_{\xi}K\log(K+2)-\frac{\log n}{128K}.
\end{equation}
Since $K=\operatorname{O}_{A}(\log\log n)$, the negative 
term on the right-hand side dominates both the positive 
term and $A\log\log n$ as $n\to\infty$. It follows that
$
e^{C_{\xi}K\log(K+2)}n^{-1/(128K)}
=\operatorname{o}\PP{(\log n)^{-A}}.
$
The remaining two terms in \eqref{eqn:E_n} decay even 
faster on this scale. Therefore,
$
E_n=\operatorname{o}\PP{(\log n)^{-A}}.
$
Substituting these estimates into \eqref{eqn:delta}, we 
conclude that
\[
\Delta_n=\operatorname{o}\PP{(\log n)^{-A}}.
\]
In particular, there exists a finite constant 
$C_{\xi,A}>0$ such that
\[
\Delta_n\leq C_{\xi,A}(\log n)^{-A}
\]
for all sufficiently large $n$. Increasing $C_{\xi,A}$ 
if necessary to account for the finitely many remaining 
values of $n\geq 3$, we obtain \eqref{velocity.main}, 
which completes the proof of 
Theorem~\ref{thm:velocidad.convergencia}.

\subsection{Proof of Theorem \ref{thm:rate.cross.moment}}

Fix $n,k,k'$ as in the statement of the theorem. For 
$0\leq j<n$, define
\[
v_j=\PP{
\cos\frac{2\pi kj}{n},
\sin\frac{2\pi kj}{n},
\cos\frac{2\pi k'j}{n},
\sin\frac{2\pi k'j}{n}
}^T,
\qquad
S_n=\frac{1}{\sqrt{n}}\sum_{j=0}^{n-1}\xi_jv_j.
\]
Then,
\begin{equation}
\label{eqn:S_n}
S_n=\frac{1}{\sqrt{n}}
\PP{
\Re Z_k(\xi),\Im Z_k(\xi),
\Re Z_{k'}(\xi),\Im Z_{k'}(\xi)
}^T,
\qquad
g(S_n)=\frac{1}{n}\abs{Z_k(\xi)Z_{k'}(\xi)}.
\end{equation}

\subsubsection{Step 1: Approximation over convex sets}

The identity
\[
\sum_{j=0}^{n-1}e^{2\pi\ii mj/n}=0,
\qquad m\in\Z\setminus n\Z,
\]
together with the assumptions $0<k<k'<n/2$, allows us 
to apply trigonometric orthogonality at the frequencies 
$2k,2k',k+k'$, and $k-k'$. Consequently,
\begin{equation}
\label{eqn:prop.orthogonal}
\norm{v_j}=\sqrt{2},
\qquad
\operatorname{Cov}(S_n)
=\frac{1}{n}\sum_{j=0}^{n-1}v_jv_j^T
=\frac{1}{2}I_4.
\end{equation}

We recall the following result due to Bentkus \cite{Bentkus_2005}.

\begin{theorem}
[Bentkus: Berry--Esseen bound for convex sets]
\label{thm:bentkus.berry.essen}
Let $X_1,\ldots,X_N$ be independent random vectors in 
$\R^d$ satisfying $\Ex{X_j}=0$, and let 
$S=\sum_{j=1}^{N}X_j$. Assume that 
$\Sigma=\operatorname{Cov}(S)$ is positive definite, and 
let $G\sim N_d(0,\Sigma)$. There exists an absolute 
constant $c>0$ such that
\[
\sup_{A\in\mathcal{C}_d}
\abs{\Pr\PP{S\in A}-\Pr\PP{G\in A}}
\leq cd^{1/4}
\sum_{j=1}^{N}\Ex{\norm{\Sigma^{-1/2}X_j}^3},
\]
where $\mathcal{C}_d$ denotes the class of all convex 
Borel subsets of $\R^d$, provided that the sum on the 
right-hand side is finite.
\end{theorem}

Note that Theorem~\ref{thm:bentkus.berry.essen} requires 
neither the summands to be identically distributed nor 
their individual covariance matrices to be invertible. 
We apply Theorem~\ref{thm:bentkus.berry.essen} with
$X_{j+1}=\xi_jv_j/\sqrt{n}$ and $\Sigma=\frac{1}{2}I_4$. 
Since $\Sigma^{-1/2}=\sqrt{2}I_4$, we have
\[
\sum_{j=0}^{n-1}
\Ex{\norm{\Sigma^{-1/2}\frac{\xi_jv_j}{\sqrt{n}}}^3}
=
\sum_{j=0}^{n-1}
\frac{8\Ex{\abs{\xi_j}^3}}{n^{3/2}}
=\frac{8\beta_3}{\sqrt{n}}.
\]
Thus, there exists an absolute constant $C_0>0$ such that
\begin{equation}
\label{eqn:paso1.delta}
\Delta_n:=
\sup_{A\in\mathcal{C}_4}
\abs{\Pr\PP{S_n\in A}-\Pr\PP{Z\in A}}
\leq C_0\beta_3n^{-1/2}.
\end{equation}

\subsubsection{Step 2: Approximation of the sublevel set 
$\LL{g\leq t}$}

Write $x=(x^{(1)},x^{(2)})$, with 
$x^{(1)},x^{(2)}\in\R^2$, so that
\[
g(x)=\norm{x^{(1)}}\norm{x^{(2)}}.
\]
The Gaussian radii
\[
R_1=\norm{Z^{(1)}},
\qquad
R_2=\norm{Z^{(2)}}
\]
are independent and have the same distribution function
\[
H(r)=1-e^{-r^2},\quad r\geq 0,
\qquad H(\infty)=1.
\]

Fix an integer $M\geq 2$ and define
\[
a_0=0,\qquad
a_i=\sqrt{-\log(1-i/M)}\quad (1\leq i<M),
\qquad a_M=\infty.
\]
Consider the partition of $[0,\infty)$ given by
\[
I_1=[0,a_1],
\qquad
I_i=(a_{i-1},a_i]\quad (2\leq i<M),
\qquad
I_M=(a_{M-1},\infty).
\]
By construction,
\begin{equation}
\label{eqn:R_1}
\Pr\PP{R_1\in I_i}=\frac{1}{M},
\qquad 1\leq i\leq M.
\end{equation}

For $t\geq 0$, set
\[
b_0=\infty,\qquad
b_i=\frac{t}{a_i}\quad (1\leq i<M),
\qquad b_M=0,
\]
and define
\begin{align*}
L_t
&=\bigcup_{i=1}^{M}
\LL{x:\norm{x^{(1)}}\in I_i,\,
\norm{x^{(2)}}\leq b_i},\\
U_t
&=\bigcup_{i=1}^{M}
\LL{x:\norm{x^{(1)}}\in I_i,\,
\norm{x^{(2)}}\leq b_{i-1}}.
\end{align*}

Whenever $\norm{x^{(1)}}\in I_i$ and 
$\norm{x^{(1)}}>0$, the endpoints of the interval 
provide the corresponding lower and upper bounds for 
$t/\norm{x^{(1)}}$. For $i=M$, the lower approximation 
requires $\norm{x^{(2)}}\leq b_M=0$, which ensures that 
the product of the two radii is zero. On the other hand, 
if $\norm{x^{(1)}}=0$, then the first radius belongs to 
$I_1$, and the choice $b_0=\infty$ allows the second 
radius to take any value. Similarly, if 
$\norm{x^{(2)}}=0$, then the condition 
$\norm{x^{(2)}}\leq b_{i-1}$ is satisfied for every 
interval. Therefore,
\begin{equation}
\label{eqn:inclusion}
L_t\subseteq A_t:=\LL{x:g(x)\leq t}\subseteq U_t.
\end{equation}
These inclusions remain valid when $t=0$.

For $a,b\in[0,\infty]$, the set
\[
C(a,b)=\LL{x:
\norm{x^{(1)}}\leq a,\,
\norm{x^{(2)}}\leq b}
\]
is convex and Borel measurable, with the usual 
interpretation when either radius is infinite. Each strip
\[
D_i(b)=\LL{x:
\norm{x^{(1)}}\in I_i,\,
\norm{x^{(2)}}\leq b}
\]
can be expressed as
\[
D_1(b)=C(a_1,b),
\qquad
D_i(b)=C(a_i,b)\setminus C(a_{i-1},b)
\quad (i\geq 2).
\]
Since $C(a_{i-1},b)\subseteq C(a_i,b)$, it follows 
from \eqref{eqn:paso1.delta} that
\[
\abs{
\Pr\PP{S_n\in D_i(b)}
-\Pr\PP{Z\in D_i(b)}
}
\leq 2\Delta_n.
\]

The strips are pairwise disjoint, since for $i\neq j$,
\[
D_i(b_i)\cap D_j(b_j)
\subseteq
\LL{x:\norm{x^{(1)}}\in I_i\cap I_j}
=\emptyset.
\]
Moreover, by construction,
\[
L_t=\bigcup_{i=1}^{M}D_i(b_i),
\qquad
U_t=\bigcup_{i=1}^{M}D_i(b_{i-1}).
\]
By the additivity of probability over disjoint sets and 
the triangle inequality, we obtain
\begin{align}
\abs{\Pr\PP{S_n\in L_t}-\Pr\PP{Z\in L_t}}
&\leq 2M\Delta_n,\\
\abs{\Pr\PP{S_n\in U_t}-\Pr\PP{Z\in U_t}}
&\leq 2M\Delta_n.
\end{align}

On the other hand, the independence of $R_1$ and $R_2$, 
together with \eqref{eqn:R_1}, yields
\begin{align}
\Pr\PP{Z\in U_t}-\Pr\PP{Z\in L_t}
&=
\sum_{i=1}^{M}
\Pr\PP{R_1\in I_i}
\CC{H(b_{i-1})-H(b_i)}
\nonumber\\
&=
\frac{1}{M}
\sum_{i=1}^{M}
\CC{H(b_{i-1})-H(b_i)}
=\frac{1}{M}.
\label{eqn:radiuos.gaussian.diff}
\end{align}
The last equality follows from the telescoping nature 
of the sum and the identities $H(b_0)=1$ and $H(b_M)=0$.

\subsubsection{Step 3: Choice of the discretization parameter}

Combining \eqref{eqn:inclusion}--\eqref{eqn:radiuos.gaussian.diff},
we obtain
\begin{align*}
\Pr\PP{S_n\in A_t}-\Pr\PP{Z\in A_t}
&\leq
\Pr\PP{S_n\in U_t}-\Pr\PP{Z\in L_t}\\
&\leq 2M\Delta_n+\frac{1}{M},\\
\Pr\PP{Z\in A_t}-\Pr\PP{S_n\in A_t}
&\leq
\Pr\PP{Z\in U_t}-\Pr\PP{S_n\in L_t}\\
&\leq 2M\Delta_n+\frac{1}{M}.
\end{align*}
Consequently,
\[
\sup_{t\geq 0}
\abs{
\Pr\PP{g(S_n)\leq t}
-\Pr\PP{g(Z)\leq t}
}
\leq 2MC_0\beta_3n^{-1/2}+\frac{1}{M}.
\]

Choose $M=\lceil n^{1/4}\rceil$. Then
$M\leq 2n^{1/4}$ and $M^{-1}\leq n^{-1/4}$. Moreover, 
by Lyapunov's inequality,
\[
\beta_3=\Ex{\abs{\xi_0}^3}
\geq\PP{\Ex{\abs{\xi_0}^2}}^{3/2}
=1.
\]
It follows that
\[
\sup_{t\geq 0}
\abs{
\Pr\PP{g(S_n)\leq t}
-\Pr\PP{g(Z)\leq t}
}
\leq (4C_0+1)\beta_3n^{-1/4}.
\]
This completes the proof of Theorem~\ref{thm:rate.cross.moment}.

\subsection{$q$--Demmel condition number: the Rademacher case}

In what follows, we establish bounds for the quantity
\[
\frac{1}{q}\Ex{
\ln\PP{\sum_{k=0}^{n-1}\sigma_k^q\PP{\mathcal{C}_n}}
}
\]
in the case where $\xi_0$ follows a Rademacher distribution.

\begin{lemma}
\label{lem:q.norma.rademacher}
Suppose that $\xi_0$ follows a Rademacher distribution. 
Then, for every $q\geq 2$,
\begin{equation}
\label{eqn:sigma.max.rademacher}
\frac{1}{q}\PP{1+\frac{q}{2}}\ln n
\leq
\frac{1}{q}\Ex{
\ln\PP{\sum_{k=0}^{n-1}\sigma_k^q\PP{\mathcal{C}_n}}
}
\leq
\frac{1}{q}\PP{1+\frac{q}{2}}\ln n+C_q,
\end{equation}
where $C_q>0$ is a constant depending only on $q$.
\end{lemma}

\begin{proof}
Since the function $f(x)=x^{q/2}$ is convex on 
$[0,\infty)$ for $q\geq 2$, Jensen's inequality yields
\[
\PP{
\frac{1}{n}\sum_{k=0}^{n-1}
\sigma_k^2\PP{\mathcal{C}_n}
}^{q/2}
\leq
\frac{1}{n}\sum_{k=0}^{n-1}
\PP{\sigma_k^2\PP{\mathcal{C}_n}}^{q/2}
=
\frac{1}{n}\sum_{k=0}^{n-1}
\sigma_k^q\PP{\mathcal{C}_n}.
\]
Since the entries of $\mathcal{C}_n$ take values in 
$\{-1,1\}$, the Parseval--Plancherel identity gives
\[
\sum_{k=0}^{n-1}\sigma_k^2\PP{\mathcal{C}_n}
=
\sum_{k=0}^{n-1}\abs{Z_k(\xi)}^2
=
n\sum_{j=0}^{n-1}\xi_j^2
=n^2.
\]
Consequently,
\[
n^{q/2+1}
\leq
\sum_{k=0}^{n-1}\sigma_k^q\PP{\mathcal{C}_n}.
\]
Taking logarithms, passing to expectations, and dividing 
by $q$ yields the lower bound in 
\eqref{eqn:sigma.max.rademacher}.

To establish the upper bound, observe that the logarithm 
is concave on $(0,\infty)$. Hence, by Jensen's inequality,
\[
\Ex{
\ln\PP{\sum_{k=0}^{n-1}
\sigma_k^q\PP{\mathcal{C}_n}}
}
\leq
\ln\PP{
\Ex{\sum_{k=0}^{n-1}
\sigma_k^q\PP{\mathcal{C}_n}}
}.
\]
On the other hand, by Khintchine's inequality, there exists 
a constant $B_q>0$, depending only on $q$, such that
\[
\PP{\Ex{\sigma_k^q\PP{\mathcal{C}_n}}}^{1/q} =
\PP{\Ex{\abs{Z_k(\xi)}^q}}^{1/q}
\leq
B_q\PP{
\sum_{j=0}^{n-1}
\abs{\exp\PP{2\pi\ii jk/n}}^2
}^{1/2} =B_q n^{1/2}.
\]
Therefore, by linearity of expectation,
\[
\Ex{\sum_{k=0}^{n-1}\sigma_k^q\PP{\mathcal{C}_n}}
=
\sum_{k=0}^{n-1}\Ex{\sigma_k^q\PP{\mathcal{C}_n}}
\leq B_q^q n^{q/2+1}.
\]
Combining this estimate with the preceding application 
of Jensen's inequality, we obtain
\[
\frac{1}{q}\Ex{
\ln\PP{\sum_{k=0}^{n-1}
\sigma_k^q\PP{\mathcal{C}_n}}
} \leq
\frac{1}{q}\ln\PP{B_q^q n^{q/2+1}} =
\frac{1}{q}\PP{1+\frac{q}{2}}\ln n
+\ln B_q.
\]
Choosing $C_q>0$ sufficiently large completes the proof.
\end{proof}

\subsection{Proof of Theorem \ref{eqn:expectation.ln.kappa.q}}

We begin by observing that
\begin{align*}
\ln\kappa_{D,q}(\mathcal{C}_n)
&=
\frac{1}{q}\ln\PP{
\sum_{k=0}^{n-1}\abs{Z_k(\xi)}^q
}
-\ln\PP{
\min_{0\leq k<n}\abs{Z_k(\xi)}
}\\
&=
\frac{1}{q}\ln\PP{
\frac{1}{n}\sum_{k=0}^{n-1}
\abs{\frac{Z_k(\xi)}{\sqrt{n}}}^q
}
+\frac{2+q}{2q}\ln n - \ln\PP{\min_{0\leq k<n}\abs{Z_k(\xi)}}.
\end{align*}

Note that the logarithms are almost surely well defined. 
Indeed, the assumption that $\abs{\phi_0}$ is integrable 
implies, by the Fourier inversion theorem, that $\xi_0$ 
has a bounded continuous density. Since each $Z_k(\xi)$ 
can be written as the sum of $\xi_0$ and an independent 
random variable, possibly complex-valued, we have
$\Pr\PP{Z_k(\xi)=0}=0$ for every $0\leq k<n$. Consequently,
\[
\Pr\PP{\min_{0\leq k<n}\abs{Z_k(\xi)}>0}=1.
\]
We now analyze separately the contributions of the 
numerator and the denominator.

\subsubsection{Numerator}

To study the contribution of the numerator, define
$
X_n:=
\frac{1}{n}\sum_{k=0}^{n-1}
\abs{\frac{Z_k(\xi)}{\sqrt{n}}}^q.
$
We decompose the second moment of $\ln X_n$ as follows:
\[
\Ex\CC{(\ln X_n)^2}
=
\Ex\CC{(-\ln X_n)^2\mathds{1}_{\LL{X_n<1}}}
+
\Ex\CC{(\ln X_n)^2\mathds{1}_{\LL{X_n\geq 1}}}.
\]

Let $C\geq 1$ be an upper bound for the density of 
$\xi_0$. By Jensen's inequality and the 
Parseval--Plancherel identity, we have
\[
X_n =
\frac{1}{n}\sum_{k=0}^{n-1}
\abs{\frac{Z_k(\xi)}{\sqrt{n}}}^q \geq
\PP{
\frac{1}{n}\sum_{k=0}^{n-1}
\abs{\frac{Z_k(\xi)}{\sqrt{n}}}^2
}^{q/2} =
\PP{\frac{1}{n}\sum_{k=0}^{n-1}\xi_k^2}^{q/2}.
\]

Set
$
T_n:=\PP{\frac{q}{2}\ln(4C^2n)}^2.
$ Using the tail integral representation of the expectation, 
we obtain
\begin{align*}
&\Ex\CC{(-\ln X_n)^2\mathds{1}_{\LL{X_n<1}}} =
\int_0^\infty
\Pr\PP{X_n<e^{-\sqrt{t}}}\ud t \leq
\int_0^\infty
\Pr\PP{
\frac{1}{n}\sum_{k=0}^{n-1}\xi_k^2
\leq e^{-2\sqrt{t}/q}
}\ud t\\
&\quad=
\int_0^{T_n}
\Pr\PP{
\frac{1}{n}\sum_{k=0}^{n-1}\xi_k^2
\leq e^{-2\sqrt{t}/q}
}\ud t +
\int_{T_n}^{\infty}
\Pr\PP{
\frac{1}{n}\sum_{k=0}^{n-1}\xi_k^2
\leq e^{-2\sqrt{t}/q}
}\ud t.
\end{align*}

For the first integral, we distinguish between the events 
in which the empirical second moment is below $1/2$ 
and those in which it is at least $1/2$. Thus,
\begin{align*}
&\int_0^{T_n}
\Pr\PP{
\frac{1}{n}\sum_{k=0}^{n-1}\xi_k^2
\leq e^{-2\sqrt{t}/q}
}\ud t \\
& \leq
\int_0^{T_n}
\Pr\PP{
\frac{1}{n}\sum_{k=0}^{n-1}\xi_k^2
\leq\frac{1}{2}
}\ud t +
\int_0^{T_n}
\Pr\PP{
\frac{1}{2}\leq
\frac{1}{n}\sum_{k=0}^{n-1}\xi_k^2
\leq e^{-2\sqrt{t}/q}
}\ud t\\
&\quad\leq
T_n\Pr\PP{
\abs{\frac{1}{n}\sum_{k=0}^{n-1}\xi_k^2-1}
\geq\frac{1}{2}
}
+
\int_0^{(\frac{q}{2}\ln 2)^2}1\ud t\\
&\quad\leq
T_n\frac{4\Ex{\xi_0^4}}{n}
+\PP{\frac{q}{2}\ln 2}^2,
\end{align*}
where the last inequality follows from Chebyshev's 
inequality and the assumption $\Ex{\xi_0^2}=1$.

To estimate the second integral, observe that
\[
\LL{
\frac{1}{n}\sum_{k=0}^{n-1}\xi_k^2
\leq e^{-2\sqrt{t}/q}
}
\subseteq
\bigcap_{k=0}^{n-1}
\LL{\abs{\xi_k}\leq\sqrt{n}e^{-\sqrt{t}/q}}.
\]
By independence and boundedness of the density of $\xi_0$,
\[
\Pr\PP{
\frac{1}{n}\sum_{k=0}^{n-1}\xi_k^2
\leq e^{-2\sqrt{t}/q}
} \leq
\prod_{k=0}^{n-1}
\Pr\PP{\abs{\xi_k}\leq\sqrt{n}e^{-\sqrt{t}/q}} \leq
(2C)^n n^{n/2}e^{-n\sqrt{t}/q}.
\]
Consequently, using the change of variables $s=\sqrt{t}$,
\begin{align*}
&\int_{T_n}^{\infty}
\Pr\PP{
\frac{1}{n}\sum_{k=0}^{n-1}\xi_k^2
\leq e^{-2\sqrt{t}/q}
}\ud t \leq
(2C)^n n^{n/2}
\int_{T_n}^{\infty}e^{-n\sqrt{t}/q}\ud t\\
&\quad=
2(2C)^n n^{n/2}
\int_{\sqrt{T_n}}^{\infty}se^{-ns/q}\ud s\\
&\quad=
2(2C)^n n^{n/2}
e^{-n\sqrt{T_n}/q}
\PP{\frac{q\sqrt{T_n}}{n}+\frac{q^2}{n^2}}\\
&\quad=
\frac{2q^2}{n^2}
\PP{\frac{n}{2}\ln(4C^2n)+1}.
\end{align*}

Combining the preceding estimates yields
\begin{align*}
&\Ex\CC{(-\ln X_n)^2\mathds{1}_{\LL{X_n<1}}} \leq
\PP{\frac{q}{2}\ln(4C^2n)}^2
\frac{4\Ex{\xi_0^4}}{n}
+\PP{\frac{q}{2}\ln 2}^2 +
\frac{2q^2}{n^2}
\PP{\frac{n}{2}\ln(4C^2n)+1}.
\end{align*}
This shows that
\[
\Ex\CC{(-\ln X_n)^2\mathds{1}_{\LL{X_n<1}}}
\]
is uniformly bounded for all sufficiently large $n$.

On the other hand, by the tail integral representation 
of the expectation, Markov's inequality, and the moment 
estimate in \eqref{eqn:expectation.Z.k}, we obtain
\[
\Ex\CC{(\ln X_n)^2\mathds{1}_{\LL{X_n\geq 1}}}
=
\int_0^\infty
\Pr\PP{X_n>e^{\sqrt{t}}}\ud t \leq
\Ex{X_n}\int_0^\infty e^{-\sqrt{t}}\ud t =2\Ex{X_n} 
\leq C_q\Ex{\abs{\xi_0}^q},
\]
where $C_q>0$ is a constant depending only on $q$.

We have therefore shown that
\[
\sup_{n\geq 1}\Ex\CC{\abs{\ln X_n}^2}
\leq C_{\xi,q}<\infty,
\]
for some positive constant $C_{\xi,q}$ depending only 
on $q$ and the distribution of $\xi_0$. In particular, 
the sequence $\LL{\ln X_n}_{n\geq 1}$ is uniformly 
integrable.

From the proof of Theorem~\ref{thm:circulant.demmel.q}, 
we know that
$
X_n\stackrel{\mathrm{Pr}}{\longrightarrow}
\Gamma\PP{\frac{q}{2}+1}.
$
Since $\Gamma(q/2+1)>0$, the continuous mapping theorem 
implies that
\[
\ln X_n\stackrel{\mathrm{Pr}}{\longrightarrow}
\ln\Gamma\PP{\frac{q}{2}+1}.
\]
Combining convergence in probability with uniform 
integrability, we conclude that
\[
\Ex{\ln X_n}
\longrightarrow
\ln\Gamma\PP{\frac{q}{2}+1},
\qquad n\to\infty.
\]
Consequently,
\[
\frac{1}{q}\Ex{\ln X_n}
\longrightarrow
\frac{1}{q}\ln\Gamma\PP{\frac{q}{2}+1},
\qquad n\to\infty.
\]

\subsubsection{Denominator}

Let
$
Y_n:=\min_{0\leq k<n}\abs{Z_k(\xi)}.
$
As before, we distinguish two cases:
\[
\Ex\CC{(\ln Y_n)^2}
=
\Ex\CC{(-\ln Y_n)^2\mathds{1}_{\LL{Y_n<1}}}
+
\Ex\CC{(\ln Y_n)^2\mathds{1}_{\LL{Y_n\geq 1}}}.
\]

For $k\notin{0,\frac{n}{2}\mathds{1}_{\LL{n\textnormal{ even}}}}$,
we write
\[
Z_k(\xi)
=
\sum_{j=0}^{n-1}\xi_j\cos\theta_j
+\ii\sum_{j=0}^{n-1}\xi_j\sin\theta_j,
\]
where $\theta_j:=2\pi kj/n$. The characteristic function 
of the two-dimensional random vector associated with 
$Z_k(\xi)$ is given by
\[
\phi_{Z_k}(u,v)
=
\prod_{j=0}^{n-1}
\phi_0\PP{u\cos\theta_j+v\sin\theta_j}.
\]

Observe that there exist two indices 
$j_1,j_2\in\LL{0,\ldots,n-1}$ such that
\[
\abs{\sin(\theta_{j_1}-\theta_{j_2})}
\geq\frac{\sqrt{3}}{2}.
\]
Indeed, modulo $2\pi$, the angles $\theta_j$ correspond 
to the vertices of a regular polygon with
\[
d=\frac{n}{\gcd(n,k)}\geq 3
\]
vertices, since the real frequencies have been excluded. 
For every integer $d\geq 3$, there exists an integer $r$ 
such that
\[
\frac{\pi}{3}\leq\frac{2\pi r}{d}
\leq\frac{2\pi}{3}.
\]
Consequently, two vertices can be chosen whose angular 
separation satisfies the desired inequality.

Moreover, each vertex of the regular polygon occurs 
exactly $\gcd(n,k)$ times among the angles $\theta_j$. 
Choose an integer $s$ such that
\[
ks\equiv r\gcd(n,k)\pmod{n}.
\]
The permutation $j\mapsto j+s\pmod{n}$ decomposes the 
set of indices into disjoint cycles. Each cycle has 
length at least three, since the angular separation 
$2\pi r/d$ belongs to $[\pi/3,2\pi/3]$.

A cycle of length $\ell$ contains $\lfloor\ell/2\rfloor$ 
disjoint pairs of consecutive vertices. Since
$\lfloor\ell/2\rfloor\geq\ell/3$ for $\ell\geq 3$, 
we may select at least
\[
m:=\lfloor n/3\rfloor
\]
pairwise disjoint pairs of indices 
$(j_{l,1},j_{l,2})$, $1\leq l\leq m$, satisfying
\[
\abs{\sin(\theta_{j_{l,1}}-\theta_{j_{l,2}})}
\geq\frac{\sqrt{3}}{2}.
\]

For each $1\leq l\leq m$, define
\[
G_l(u,v):=
\prod_{p=1}^{2}
\phi_0\PP{
u\cos\theta_{j_{l,p}}+v\sin\theta_{j_{l,p}}
}.
\]
Since $\abs{\phi_0}\leq 1$, the remaining factors may 
be discarded when deriving an upper bound. Applying 
the arithmetic--geometric mean inequality yields
\begin{align*}
\int_{\R^2}\abs{\phi_{Z_k}(u,v)}\ud u\ud v
&\leq
\int_{\R^2}\prod_{l=1}^{m}\abs{G_l(u,v)}
\ud u\ud v\\
&\leq
\frac{1}{m}\sum_{l=1}^{m}
\int_{\R^2}\abs{G_l(u,v)}^m\ud u\ud v.
\end{align*}

For each $l$, consider the change of variables
\[
s_p=u\cos\theta_{j_{l,p}}
+v\sin\theta_{j_{l,p}},
\qquad p=1,2.
\]
The absolute value of the Jacobian determinant of the 
inverse transformation is
\[
\abs{J}
=
\frac{1}{
\abs{\sin(\theta_{j_{l,1}}-\theta_{j_{l,2}})}
}.
\]
It follows that
\begin{align*}
&\int_{\R^2}\abs{G_l(u,v)}^m\ud u\ud v =
\frac{1}{
\abs{\sin(\theta_{j_{l,1}}-\theta_{j_{l,2}})}
}
\PP{
\int_{-\infty}^{\infty}\abs{\phi_0(s)}^m\ud s
}^{2}\\
&\quad\leq
\frac{2}{\sqrt{3}}
\PP{
\int_{-\infty}^{\infty}\abs{\phi_0(s)}^m\ud s
}^{2}.
\end{align*}
Consequently,
\[
\int_{\R^2}\abs{\phi_{Z_k}(u,v)}\ud u\ud v
\leq
\frac{2}{\sqrt{3}}
\PP{
\int_{-\infty}^{\infty}\abs{\phi_0(s)}^m\ud s
}^{2},
\]
thereby reducing the problem to a one-dimensional 
integral.

By Lemma~\ref{lem:char}, there exists $a_{\xi}>0$ 
such that
\[
\abs{\phi_0(t)}\leq e^{-t^2/4},
\qquad \abs{t}\leq a_{\xi}.
\]
Therefore,
\[
\int_{-a_{\xi}}^{a_{\xi}}\abs{\phi_0(t)}^m\ud t
\leq
\int_{-\infty}^{\infty}e^{-mt^2/4}\ud t
=
\frac{2\sqrt{\pi}}{\sqrt{m}}.
\]

Since $\abs{\phi_0}$ is integrable, the Fourier 
inversion theorem implies that $\xi_0$ has a bounded 
continuous density. By the Riemann--Lebesgue lemma,
\[
\lim_{\abs{t}\to\infty}\abs{\phi_0(t)}=0.
\]
Moreover, the absolute continuity of the distribution 
of $\xi_0$ ensures that $\abs{\phi_0(t)}<1$ for every 
$t\neq 0$. By continuity, it follows that
\[
\rho:=
\sup_{\abs{t}\geq a_{\xi}}\abs{\phi_0(t)}
<1.
\]
Hence, the contribution of the region 
$\abs{t}\geq a_{\xi}$ decays exponentially as $m$ 
increases. More precisely,
\[
\int_{\abs{t}\geq a_{\xi}}\abs{\phi_0(t)}^m\ud t
\leq
\rho^{m-1}
\int_{-\infty}^{\infty}\abs{\phi_0(t)}\ud t.
\]
Combining the preceding estimates, we obtain
\[
\int_{-\infty}^{\infty}\abs{\phi_0(t)}^m\ud t
\leq\frac{C_{\xi}}{\sqrt{m}}.
\]

Recalling that $m=\lfloor n/3\rfloor$, we conclude that, 
uniformly over all nonreal frequencies,
\[
\int_{\R^2}\abs{\phi_{Z_k}(u,v)}\ud u\ud v
\leq\frac{C_{\xi}}{n}.
\]
By the Fourier inversion theorem, the random vector 
$(\Re Z_k(\xi),\Im Z_k(\xi))$ has a bounded continuous 
density $f_{Z_k}$ satisfying
\[
\norm{f_{Z_k}}_{\infty}
\leq
\frac{1}{(2\pi)^2}
\int_{\R^2}\abs{\phi_{Z_k}(u,v)}\ud u\ud v
\leq\frac{C_{\xi}}{n}.
\]
Consequently, for every $y\geq 0$,
\[
\Pr\PP{\abs{Z_k(\xi)}\leq y}
\leq\frac{C_{\xi}y^2}{n}.
\]

For the real frequencies, namely $k=0$ and, when $n$ 
is even, $k=n/2$, the corresponding one-dimensional 
characteristic functions satisfy
\[
\abs{\phi_{Z_k}(t)}=\abs{\phi_0(t)}^n.
\]
Thus, by the preceding one-dimensional estimates and 
the Fourier inversion theorem, the corresponding 
densities satisfy
\[
\norm{f_{Z_k}}_{\infty}
\leq\frac{1}{2\pi}
\int_{\R}\abs{\phi_0(t)}^n\ud t
\leq\frac{C_{\xi}}{\sqrt{n}}.
\]
It follows that, for every $y\geq 0$,
\[
\Pr\PP{\abs{Z_k(\xi)}\leq y}
\leq C_{\xi}\frac{y}{\sqrt{n}}.
\]

Combining the estimates for the real and nonreal 
frequencies with the union bound, we obtain
\[
\Pr\PP{Y_n\leq y} \leq
\sum_{k=0}^{n-1}
\Pr\PP{\abs{Z_k(\xi)}\leq y}\leq
C_{\xi}\CC{
\frac{y}{\sqrt{n}}+
n\frac{y^2}{n}
}.
\]

We may now estimate the first contribution to the 
second moment of $\ln Y_n$. Using the tail integral 
representation of the expectation, we obtain
\begin{align*}
\Ex\CC{(-\ln Y_n)^2\mathds{1}_{\LL{Y_n<1}}}
&\leq
\int_0^{\infty}
\Pr\PP{Y_n\leq e^{-\sqrt{t}}}\ud t\\
&\leq
C_{\xi}\int_0^{\infty}
\CC{
\frac{e^{-\sqrt{t}}}{\sqrt{n}}
+e^{-2\sqrt{t}}
}\ud t\\
&=
C_{\xi}\CC{\frac{2}{\sqrt{n}}+\frac{1}{2}}.
\end{align*}

To estimate the second contribution, we apply 
Theorem~\ref{thm:velocidad.convergencia} with $A=3$, 
together with the explicit tail estimate in the 
Gaussian case.

Let
$
Y_n(g):=\min_{0\leq k<n}\abs{Z_k(g)}.
$
In the Gaussian case, the real Fourier modes and one 
representative from each pair of conjugate nonreal 
Fourier modes are mutually independent. If $r_n$ 
denotes the number of real frequencies and 
$m_n=(n-r_n)/2$, then
\[
\Pr\PP{Y_n(g)>y}
=
e^{-m_ny^2/n}
\PP{
2\PP{1-\Phi(y/\sqrt{n})}
}^{r_n},
\]
where $\Phi$ denotes the standard Gaussian distribution 
function. Using the inequality
\[
2(1-\Phi(x))\leq e^{-x^2/2},
\qquad x\geq 0,
\]
and noting that $2m_n+r_n=n$, we obtain
\[
\Pr\PP{Y_n(g)>y}\leq e^{-y^2/2}.
\]

Consequently,
\begin{align*}
&\Ex\CC{(\ln Y_n)^2\mathds{1}_{\LL{Y_n\geq 1}}} =
\int_0^{\infty}
\Pr\PP{Y_n>e^{\sqrt{t}}}\ud t\\
&\quad=
\int_0^{(\ln n)^2}
\Pr\PP{Y_n>e^{\sqrt{t}}}\ud t
+
\int_{(\ln n)^2}^{\infty}
\Pr\PP{Y_n>e^{\sqrt{t}}}\ud t\\
&\quad\leq
\int_0^{(\ln n)^2}
\CC{
\Pr\PP{Y_n(g)>e^{\sqrt{t}}}
+\frac{C_{\xi,3}}{(\ln n)^3}
}\ud t +
\int_{(\ln n)^2}^{\infty}
\Pr\PP{\abs{Z_0(\xi)}^2>e^{2\sqrt{t}}}\ud t\\
&\quad\leq
\int_0^{\infty}
e^{-\frac{1}{2}e^{2\sqrt{t}}}\ud t
+\frac{C_{\xi,3}}{\ln n}
+n\int_{(\ln n)^2}^{\infty}
e^{-2\sqrt{t}}\ud t\\
&\quad=
\int_0^{\infty}
e^{-\frac{1}{2}e^{2\sqrt{t}}}\ud t
+\frac{C_{\xi,3}}{\ln n}
+\frac{2\ln n+1}{2n},
\end{align*}
where we have used Markov's inequality and the identity
\[
\Ex{\abs{Z_0(\xi)}^2}=n.
\]
Since
\[
\int_0^{\infty}
e^{-\frac{1}{2}e^{2\sqrt{t}}}\ud t<\infty,
\]
the preceding estimates imply that
\[
\sup_{n\geq 3}\Ex\CC{(\ln Y_n)^2}
\leq C_{\xi}<\infty.
\]
In particular, the family $\LL{\ln Y_n}_{n\geq 3}$ is 
uniformly integrable.

Since $Y_n$ converges in distribution to a random 
variable $\RR$ having a Rayleigh distribution with 
scale parameter one, the continuous mapping theorem 
gives
\[
\ln Y_n\xrightarrow{\mathrm{d}}\ln\RR.
\]
Combining convergence in distribution with uniform 
integrability, we conclude that
\[
\Ex{\ln Y_n}
\longrightarrow
\Ex{\ln\RR}
=
\frac{\ln 2-\gamma}{2},
\qquad n\to\infty,
\]
where $\gamma$ denotes the Euler--Mascheroni constant.

\providecommand{\bysame}{\leavevmode\hbox to3em{\hrulefill}\thinspace}
\providecommand{\MR}{\relax\ifhmode\unskip\space\fi MR }
\providecommand{\MRhref}[2]{%
  \href{http://www.ams.org/mathscinet-getitem?mr=#1}{#2}
}
\providecommand{\href}[2]{#2}

\end{document}